\documentclass[11pt,reqno]{article}
\usepackage[a4paper,margin=1.15in]{geometry}
\usepackage[T1]{fontenc}
\usepackage{amsmath,amssymb,amsthm,mathtools}
\usepackage{newtxtext,newtxmath}
\ifdefined\pdfglyphtounicode
  \pdfglyphtounicode{simequal}{2245}
  \pdfglyphtounicode{notsimequal}{2247}
  \pdfglyphtounicode{nequivalence}{2262}
  \pdfglyphtounicode{parenleftbig}{0028}
  \pdfglyphtounicode{parenrightbig}{0029}
  \pdfglyphtounicode{parenleftbigg}{0028}
  \pdfglyphtounicode{parenrightbigg}{0029}
  \pdfglyphtounicode{braceleftBigg}{007B}
  \pdfglyphtounicode{bracelefttp}{23A7}
  \pdfglyphtounicode{braceleftmid}{23A8}
  \pdfglyphtounicode{braceleftbt}{23A9}
  \pdfglyphtounicode{braceex}{23AA}
  \pdfglyphtounicode{hatwide}{0302}
  \pdfglyphtounicode{parenlefttpA}{239B}
  \pdfglyphtounicode{parenrighttpA}{239E}
  \pdfglyphtounicode{parenleftbtA}{239D}
  \pdfglyphtounicode{parenrightbtA}{23A0}
  \pdfglyphtounicode{parenleftexA}{239C}
  \pdfglyphtounicode{parenrightexA}{239F}
  \pdfglyphtounicode{summationtext.1}{2211}
  \pdfglyphtounicode{summationtext}{2211}
  \pdfglyphtounicode{producttext.1}{220F}
  \pdfglyphtounicode{producttext}{220F}
  \pdfglyphtounicode{productdisplay.1}{220F}
  \pdfglyphtounicode{productdisplay}{220F}
  \pdfglyphtounicode{unionsqtext.1}{2A06}
  \pdfglyphtounicode{unionsqtext}{2A06}
  \pdfglyphtounicode{unionsqdisplay.1}{2A06}
  \pdfglyphtounicode{unionsqdisplay}{2A06}
\fi
\usepackage{accsupp}
\let\originalmapsto\mapsto
\let\originallongmapsto\longmapsto
\renewcommand{\mapsto}{\mathrel{\BeginAccSupp{method=hex,unicode,ActualText=21A6}\originalmapsto\EndAccSupp{}}}
\renewcommand{\longmapsto}{\mathrel{\BeginAccSupp{method=hex,unicode,ActualText=27FC}\originallongmapsto\EndAccSupp{}}}
\newcommand{\copymathaccent}[2]{\mathord{\BeginAccSupp{method=hex,unicode,ActualText=#1}#2\EndAccSupp{}}}
\newcommand{\quotz}{\copymathaccent{007A0304}{\bar z}}
\newcommand{\quottheta}{\copymathaccent{03B80304}{\bar\theta}}
\newcommand{\quotT}{\copymathaccent{D835DCAF0304}{\bar{\mathcal T}}}

\usepackage{microtype}
\usepackage{booktabs}
\usepackage{array}
\usepackage{enumitem}
\usepackage{aliascnt}
\usepackage{tikz}
\usepackage{hyperref}
\usepackage[nameinlink,capitalise,noabbrev]{cleveref}
\usepackage{fancyhdr}
\usepackage{etoolbox}

\makeatletter
\patchcmd{\@maketitle}{\vskip 2em}{\vskip 0.1em}{}{}
\makeatother

\hypersetup{
  colorlinks=true,
  linkcolor=blue!45!black,
  citecolor=blue!45!black,
  urlcolor=blue!45!black,
  pdftitle={Optimal colourings of Cayley tables of finite groups},
  pdfauthor={Mulin Tang},
  pdflang={en-GB},
  pdfkeywords={Latin square, Cayley table, chromatic number, partial transversal, finite group}
}

\setlist{nosep,leftmargin=2em}
\allowdisplaybreaks

\newtheorem{theorem}{Theorem}[section]
\newaliascnt{proposition}{theorem}
\newtheorem{proposition}[proposition]{Proposition}
\aliascntresetthe{proposition}
\newaliascnt{lemma}{theorem}
\newtheorem{lemma}[lemma]{Lemma}
\aliascntresetthe{lemma}
\newaliascnt{corollary}{theorem}
\newtheorem{corollary}[corollary]{Corollary}
\aliascntresetthe{corollary}
\theoremstyle{definition}
\newaliascnt{definition}{theorem}
\newtheorem{definition}[definition]{Definition}
\aliascntresetthe{definition}
\theoremstyle{definition}
\newaliascnt{remark}{theorem}
\newtheorem{remark}[remark]{Remark}
\aliascntresetthe{remark}
\crefname{theorem}{Theorem}{Theorems}
\crefname{proposition}{Proposition}{Propositions}
\crefname{lemma}{Lemma}{Lemmas}
\crefname{corollary}{Corollary}{Corollaries}
\crefname{definition}{Definition}{Definitions}
\crefname{remark}{Remark}{Remarks}
\Crefname{remark}{Remark}{Remarks}

\newcommand{\F}{\mathbb F}
\newcommand{\Z}{\mathbb Z}
\DeclareMathOperator{\id}{id}
\newcommand{\cartprod}{\mathbin{\square}}

\title{Optimal colourings of Cayley tables\\of finite groups}
\author{Mulin Tang\thanks{School of Mathematical Sciences, Zhejiang University,
866 Yuhangtang Road, Hangzhou 310058, Zhejiang, China.
\texttt{22535004@zju.edu.cn}.}}
\date{December 2026}

\begin{document}
\maketitle

\begin{abstract}
Let $\chi(L)$ denote the least number of partial transversals
required to partition a Latin square $L$ of order $N$.
It is conjectured that $\chi(L)\leq N+2$ for every Latin square
of order $N$. We consider this problem for the Cayley table $L_G$ of a
finite group $G$. Let $G$ be a finite group of order $N$ and let $P$ be a Sylow $2$-subgroup of $G$.
When $P$ is nontrivial and cyclic, we prove that $\chi(L_G)=N+2$
and construct a colouring with $N$ colour classes of size $N-1$
and two of size $N/2$. Otherwise, the Hall--Paige theorem gives
$\chi(L_G)=N$.
\end{abstract}



\section{Introduction}\label{main:sec}

A \emph{Latin square} $L$ of order $N$ is an $N\times N$ array in which
each row and column contains each of $N$ symbols exactly once.
A \emph{partial transversal} of size $k$ is a choice of $k$ cells such
that no two share a row, column or symbol.
A partial transversal is called a \emph{transversal} if its size is $N$, and a \emph{near transversal} if its size is $N-1$. 
A \emph{colouring} of $L$ is a partition of $L$ into partial
transversals, called \emph{colour classes}.
The \emph{chromatic number} $\chi(L)$ is the least number of colours
required to colour $L$.
Clearly $\chi(L)\ge N$, with equality if and only if $L$ can be
partitioned into transversals.

It has been conjectured in~\cite{BGMM,CK} that every Latin square $L$ of
order $N$ satisfies
\[
  \chi(L)\le \begin{cases}
    N+1, &\text{if }N\text{ is odd},\\
    N+2, &\text{if }N\text{ is even}.
  \end{cases}
\]
We prove this conjecture for the Cayley tables of finite groups.

\nopagebreak
\begin{theorem}\label{main:classification}
For a finite group $G$ of order $N$, let $L_G$ denote the Cayley table
of $G$ and let $P$ be a Sylow $2$-subgroup of $G$.
Then
\[
  \chi(L_G)= \begin{cases}
    N, &\text{if }P\text{ is trivial or noncyclic},\\
    N+2, &\text{if }P\text{ is nontrivial and cyclic}.
  \end{cases}
\]
If $P$ is nontrivial and cyclic, then there exists a partition of $L_G$
into $N$ near transversals and two partial transversals of size $N/2$.
\end{theorem}

Hall and Paige conjectured that $L_G$ has a
transversal if and only if $P$ is trivial or noncyclic.
This conjecture was proved by Wilcox, Evans and
Bray~\cite{Bray,Evans,HallPaige,Wilcox}.
If $L_G$ has a transversal then it has a partition into $N$
transversals~\cite{Wanless} and hence $\chi(L_G)=N$.
Otherwise, $N+1$ partial transversals cover at most
$(N+1)(N-1)=N^2-1$ cells, so $\chi(L_G)\ge N+2$~\cite{GHM}.
For $N\ge3$, Goddyn, Halasz and Mahmoodian~\cite{GHM} proved that
$\chi(L_G)\le\min\{3N/2,N+2N/|P|\}$. Combining colourings
of the tables of a normal subgroup of $G$ and the corresponding
quotient, they obtained the second of these bounds.
For cyclic groups, Cavenagh and Kuhl~\cite{CK} gave explicit colourings
which establish the formula whenever $N\not\equiv6\pmod{12}$.

The union of two disjoint transversals of $L$ is an example of a
\emph{$2$-plex}, that is, a set of $2N$ cells in which each row,
column and symbol occurs twice.
Wanless~\cite{Wanless} proved that if $P$ is nontrivial and cyclic
then $L_G$ has no transversal but has a partition into $2$-plexes.
By pairing consecutive diagonals to form $2$-plexes, Besharati,
Goddyn, Mahmoodian and Mortezaeefar~\cite{BGMM} obtained an
$(N+2)$-colouring of the cyclic table for every even $N$.
Goddyn, Halasz and Mahmoodian~\cite{GHM} used a suitable ordering
of the rows and columns to extend this method to abelian groups.
Shokri and Akbari~\cite{SA2026} used a partition into $2$-plexes
to obtain an $(N+2)$-colouring for dihedral groups of order $N=2n$
with $n\ge5$ odd. 

Goddyn and Halasz~\cite{GHNear} proved that the Cayley table of every
finite group has a near transversal.
To prove the last assertion of \cref{main:classification} we need
$N$ disjoint near transversals for which the remaining $N$ cells
can be partitioned into two partial transversals of equal size.
Our starting point is a construction of Wanless~\cite{Wanless} for
lifting a partition into $2$-plexes from a quotient table to $L_G$.
For each $2$-plex in the quotient table we form a $2$-plex in $L_G$
by taking a transversal from each of the corresponding blocks.
We show how to use this construction to lift a partition
in which a pair of cells bearing the same symbol has been marked
in each $2$-plex.
The crucial point is to choose the transversals so that the unmarked
cells of each part split into two near transversals and the marked
cells of \emph{all} the parts can be coloured with the same two colours.
This allows us to construct the required partitions by induction
for all groups $G\not\cong S_3$ with a nontrivial cyclic Sylow
$2$-subgroup.

The paper is organized as follows. In \cref{prelim:sec} we show how to obtain the required colouring
from a partition with marked pairs.
We give a direct colouring of $L_{S_3}$ and construct such partitions
for cyclic groups of even order.
In \cref{liftall:sec} we establish sufficient conditions for lifting a
partition from $L_{G/K}$ to $L_G$, where $K$ is a normal subgroup of
odd order.
The case where $G$ has a cyclic normal $3$-subgroup of $2$-power index
is considered in \cref{cy:sec}.
In \cref{local:sec} we construct the complete mappings needed for the
lift, and in \cref{affine:sec:uniform} we deal with extensions of $S_3$
by elementary abelian $p$-groups with $p\ge5$.
Finally, in \cref{gns:sec} we complete the proof of
\cref{main:classification} by induction.

\clubpenalty=5000
\widowpenalty=5000
\displaywidowpenalty=5000
\brokenpenalty=500

\section{From marked pairs to colourings}\label{prelim:sec}

If $L_G$ has no transversal, then $\chi(L_G)\ge N+2$.
In this section we establish a sufficient condition for equality.
We use bipartite graphs to colour the unmarked cells of each
$2$-plex and the marked cells of the whole table.

\begin{definition}\label{prelim:def:notation}
Let $L$ be a Latin square of order $N$. We use the following notation.
\begin{enumerate}[label=\textup{(\roman*)}]
\item We identify $L$ with the set of triples $(r,c;s)$ for which
the symbol in row $r$ and column $c$ is $s$. 
The Cayley table $L_G$ is the Latin square whose entry in row $r$
and column $c$ is $rc$.
\item For $X\subseteq L$, let $\Gamma(X)$ be the graph with vertex
set $X$ in which two distinct cells are adjacent if and only if they
have a row, column or symbol in common. For a $2$-plex $\mathcal B$
and $v\in\mathcal B$, let $Rv$, $Cv$ and $Sv$ denote the other cell
of $\mathcal B$ in the row, column and symbol class of $v$, respectively.
\item For $v=(r,c;s)$ let $\rho_R(v)=r$, $\rho_C(v)=c$ and
$\rho_S(v)=s$. For $D\in\{R,C,S\}$ let $m_D(X)$ be the largest
number of cells of $X$ having the same value of $\rho_D$.
\item Let $\operatorname{Sym}(X)$ denote the symmetric group on $X$,
with identity $\id_X$. Here we count fixed points as $1$-cycles.
\item A \emph{complete mapping} of a group $K$ is a permutation
$f$ of $K$ such that $x\mapsto xf(x)$ is also a permutation of $K$.
\end{enumerate}
\end{definition}

\begin{remark}\label{prelim:rem:views}
The partial transversals of $L$ are precisely the independent sets
in $\Gamma(L)$. In particular, a transversal is an independent set
of size $N$. A colouring of $L$ is a partition of its cells into
independent sets of $\Gamma(L)$. To partition a set $X$ of cells
into two partial transversals it suffices to show that $\Gamma(X)$
is bipartite. To record the column chosen in each row of $L_K$ it
is useful to think of a transversal as a complete mapping of $K$.
\end{remark}

All groups below are finite. We write $C_m$ for the cyclic group of order $m$,
$\Z_m=\Z/m\Z$ for its additive model.

Since any two
coordinates determine a cell, the involutions $R,C,S$ give three
disjoint perfect matchings of $\Gamma(\mathcal B)$ for any $2$-plex
$\mathcal B$. We prescribe the symbol matching in all parts of the
partition by fixing an involution $z\in G$ and letting
\[
   \mathcal T=\mathcal T_z\colon L_G\to L_G,\qquad
   (r,c;s)\longmapsto(rz,zc;s)\quad(s=rc).
\]
Since $(rz)(zc)=rc$ and $z\ne1$, the map $\mathcal T$ pairs distinct
cells of equal symbol. It preserves row and column edges. Thus on every
$\mathcal T$-invariant $2$-plex,
$S=\mathcal T$, $SR=RS$ and $SC=CS$.

For graphs, $V(X)$ denotes the vertex set of $X$, and $P_j,K_j,\mathcal C_j$
denote the path, complete graph and cycle on $j$ vertices. In the Cartesian
product $X\cartprod Y$ two vertices of $V(X)\times V(Y)$ are adjacent if
they agree in one coordinate and are adjacent in the other. We take
$V(K_2)=\{0,1\}$ and call $\mathcal C_j\cartprod K_2$ a \emph{prism} for $j\ge3$.

The $R$-edges and $C$-edges form disjoint even cycles. If $S$ pairs opposite
vertices on a cycle of length $2\ell$, the component is a
\emph{M\"obius ladder} $M_\ell$ ($\ell\ge2$). With vertices indexed by
$\Z_{2\ell}$, its \emph{rim} edges are $\{i,i+1\}$ and its \emph{rungs}
are $\{i,i+\ell\}$. In particular, $M_2=K_4$. The alternating colouring
of the rim separates the ends of each rung exactly when $\ell$ is odd.

Goddyn and Halasz~\cite{GHNear} obtained a near transversal in a group
table without a transversal by finding an independent set in the
disjoint union of a M\"obius ladder and bipartite prisms.
We need such a decomposition for each $2$-plex, with a choice of one
rung in each ladder such that the ends of the chosen rungs can all be
coloured with two colours.

In the following definition $\Lambda_i$
denotes the union of the components other than the distinguished
ladder and may be empty.

\begin{definition}\label{liftall:def}
We say that $(L_G,\mathcal T_z)$ has the \emph{$2$-plex decomposition property}
$\mathcal P(G,z)$ if there is a partition $L_G=\bigsqcup_{i=1}^{N/2}\mathcal B_i$
into $\mathcal T_z$-invariant $2$-plexes with the following properties.
\begin{enumerate}[label=\textup{(\roman*)}]
\item For $1\le i\le N/2$, $\Gamma(\mathcal B_i)\cong M_{\ell_i}\sqcup\Lambda_i$, where $\ell_i$ is even
and $\Lambda_i$ is bipartite. On $M_{\ell_i}$, $R,C$ alternate on the rim
and $S$ pairs opposite vertices.
\item There is a choice of marked rungs $e_i=\{v_i,Sv_i\}$, $v_i\in V(M_{\ell_i})$
$(1\le i\le N/2)$, for which $\Gamma(E)$ is bipartite, where $E=\bigsqcup_{i=1}^{N/2}e_i$.
\end{enumerate}
\end{definition}

Every isomorphism $\alpha\colon G\to G'$ acts coordinatewise on cells,
preserves the row, column and symbol matchings and satisfies
$\alpha\mathcal T_z=\mathcal T_{\alpha(z)}\alpha$. Hence
$\mathcal P(G,z)\iff\mathcal P(G',\alpha(z))$.

\begin{lemma}\label{prelim:lem:colouring}
If $\mathcal P(G,z)$ holds, then $L_G$ splits into $N$ near transversals
and two partial transversals of size $N/2$.
\end{lemma}

\begin{proof}
Fix $\mathcal B_i$. Deleting both ends of the marked rung leaves
two rim paths joined by the remaining rungs. Hence
\[
  \Gamma(\mathcal B_i\setminus E)\cong
  (P_{\ell_i-1}\cartprod K_2)\sqcup\Lambda_i.
\]
This graph is bipartite, and its $N-1$ symbol edges form a perfect
matching. Each colour class therefore has size $N-1$. The $N/2$ parts
give $N$ near transversals. By \cref{liftall:def}\textup{(ii)} we can
also two-colour $E$, using each colour once on each marked rung.
\end{proof}

To check \cref{liftall:def}\textup{(ii)} we use the multiplicities
$m_R,m_C,m_S$ of \cref{prelim:def:notation}\textup{(iii)}.
Choose one end of each marked rung to form $Y$, so
$E=Y\sqcup\mathcal T Y$, where $\mathcal T Y=\{\mathcal T v:v\in Y\}$.
Adapting the argument of~\cite{SA2026}, we show that $\Gamma(E)$ is
bipartite whenever
\[
  m_S(Y)=1,\qquad m_D(Y)\le2,\qquad
  \rho_D(Y)\cap\rho_D(\mathcal T Y)=\varnothing\quad(D\in\{R,C\}).
\]

Indeed, every cycle of $\Gamma(Y)$ alternates between row and column edges,
since each vertex has at most one neighbour of either kind and no
symbol neighbour. Thus $\Gamma(Y)$ is bipartite. The map $\mathcal T$
carries it isomorphically onto $\Gamma(\mathcal T Y)$, and the only
edges between the two graphs are the marked rungs. This gives the isomorphism
\begin{equation}\label{prelim:eq:paired-graph}
  \begin{gathered}
    f\colon\Gamma(Y)\cartprod K_2\longrightarrow\Gamma(Y\cup\mathcal T Y),\\
    f(v,\epsilon)=
    \begin{cases}
      v,&\epsilon=0,\\
      \mathcal T v,&\epsilon=1,
    \end{cases}
    \qquad v\in V(\Gamma(Y))=Y,\quad\epsilon\in V(K_2)=\{0,1\}.
  \end{gathered}
\end{equation}
Thus any two-colouring $\kappa\colon Y\to\Z_2$ extends to
$\kappa'\colon Y\cup\mathcal T Y\to\Z_2$ by
\[
  \kappa'(f(v,\epsilon))=\kappa(v)+\epsilon\pmod2
  \qquad(v\in Y,\ \epsilon\in\{0,1\}).
\]

\goodbreak
To apply \cref{prelim:lem:colouring} we use the following description
of the groups for which $L_G$ has no transversal.
\begin{lemma}\label{prelim:lem:reduction}
Suppose that $P$ is a nontrivial cyclic Sylow $2$-subgroup of $G$.
Then $G=H\rtimes P$ for some $H$ of odd order~\cite{GHM}. Moreover,
$H$ is characteristic in $G$.
\end{lemma}

\begin{proof}
We halve the Sylow $2$-subgroup at each step by taking a characteristic
subgroup of index two. For a finite group $U$ let
\[
  \lambda_g(x)=gx,\qquad
  \varepsilon_U(g)=\operatorname{sgn}(\lambda_g)\quad(g,x\in U).
\]
Since $\lambda_{gh}=\lambda_g\lambda_h$ and
$\lambda_{\alpha(g)}=\alpha\lambda_g\alpha^{-1}$ for
$\alpha\in\operatorname{Aut}(U)$, $\varepsilon_U\colon U\to\{\pm1\}$ is a
homomorphism and $\ker\varepsilon_U$ is characteristic in $U$.

If $\langle u\rangle\in\operatorname{Syl}_2(U)$ has order $m>1$,
$\lambda_u$ has $|U|/m$ cycles of length $m$. Hence
\[
 \varepsilon_U(u)=(-1)^{(m-1)|U|/m}=-1,\qquad
 \langle u\rangle\cap\ker\varepsilon_U=\langle u^2\rangle.
\]
Thus $[U:\ker\varepsilon_U]=2$ and $\langle u^2\rangle$ is a Sylow
$2$-subgroup of the kernel.

Write $P=\langle b\rangle$ with $|b|=2^d$. Starting with $G_0=G$, put
$G_{i+1}=\ker\varepsilon_{G_i}$ for $0\le i<d$. Applying the preceding
calculation with $u=b^{2^i}$ gives
\[
   [G:G_i]=2^i,\qquad P\cap G_i=\langle b^{2^i}\rangle
       \in\operatorname{Syl}_2(G_i)\qquad(0\le i\le d).
\]
As each $G_{i+1}$ is characteristic in $G_i$, $H=G_d$ is characteristic in
$G$. Now $|H|=N/|P|$ is odd and $H\cap P=1$, so $G=H\rtimes P$.
\end{proof}

For the groups in \cref{prelim:lem:reduction} other than $S_3$,
\cref{prelim:lem:colouring} reduces the colouring problem to the
following theorem, proved in \cref{gns:sec}.
\nopagebreak
\begin{theorem}\label{full:thm:allodd}
Let $G=H\rtimes\langle a\rangle$, where $|H|$ is odd and $|a|=m=2^d\ge2$.
Put $z=a^{m/2}$. Then
\[
  G\not\cong S_3\quad\Longrightarrow\quad\mathcal P(G,z).
\]
\end{theorem}

We first dispose of the exception in \cref{full:thm:allodd}.
Although $\chi(L_{S_3})=8$~\cite{BGMM,GHM}, we also require the
sizes of the colour classes specified in \cref{main:classification}.

\begin{lemma}\label{prelim:lem:six}
The table $L_{S_3}$ can be partitioned into six near transversals
and two partial transversals of size three.
\end{lemma}

\begin{proof}
To obtain the six near transversals from a single one, let $S_3$ act by
\[
    g\cdot(x,y)=(gx,yg^{-1})\qquad(g,x,y\in S_3).
\]
The action permutes rows and columns and conjugates the symbol $xy$,
so it preserves near transversals. It fixes $yx$, and the unique element
taking row $x$ to row $x'$ is $x'x^{-1}$. The orbits are therefore
\[
  \mathcal O_a=\{(x,ax^{-1}):x\in S_3\}\qquad(a\in S_3),
\]
each meeting every row and column once.

A near transversal meeting five orbits once each has six translates
partitioning their union. In the omitted orbit $\mathcal O_a$ each
conjugate $xax^{-1}$ occurs $|C_{S_3}(a)|$ times, where $C_{S_3}(a)$
is the centraliser of $a$. Two colours require
$|C_{S_3}(a)|\le2$, so $a$ must be a transposition.

Let $s,t,u$ be the three distinct transpositions in $S_3$ and let $r$
be either of its two $3$-cycles. We leave $\mathcal O_s$ for the last
two colours and put
\begin{equation}\label{e3:eq:s3-colouring}
  Y_0=\{(s,s),\ (r,r),\ (r^{-1},r^{-1}),\ (1,t),\ (u,1)\}.
\end{equation}
The rows are distinct, as are the columns. For the five cells in
order, $xy=yx$ takes the values $1,r^{-1},r,t,u$. Thus $Y_0$ is a
near transversal meeting each $\mathcal O_a$ with $a\ne s$ once, and
\[
  \bigsqcup_{g\in S_3}g\cdot Y_0
    =\bigsqcup_{a\ne s}\mathcal O_a
    =(S_3\times S_3)\setminus\mathcal O_s.
\]
In $\mathcal O_s$ we have
\[
  xsx^{-1}=x's(x')^{-1}
  \iff x'\in xC_{S_3}(s)=\{x,xs\}.
\]
The two rows in each symbol class of $\mathcal O_s$ have opposite
signs. Hence the two sets
$\{(x,sx^{-1}):x\in S_3,\ \operatorname{sgn}(x)=\delta\}$, $\delta=\pm1$,
are partial transversals of size three.
\end{proof}

We next prove \cref{full:thm:allodd} for cyclic groups of even order.
We shall use the resulting partitions to start the induction in
\cref{gns:sec}.

Let $m=2M$ with $M\ge1$. We identify $C_m$ with $\Z_m$, so that
the unique involution is $M$. For $r\mid n$ with $r,n>0$, multiplication
by $r$ identifies $\Z_{n/r}$ with $r\Z_n=\{ri:i\in\Z_n\}$. For
$a\in r\Z_n$ denote its preimage in $\Z_{n/r}$ by $a/r$. Thus $2i=a$
in $\Z_{2M}$ is equivalent to $i\equiv a/2\pmod M$ for even $a$.

For $d\in\Z_m$ let $T_d=\{(i,i+d;2i+d):i\in\Z_m\}$.
Pair consecutive diagonals by putting
$\mathcal D_d=T_d\sqcup T_{d+1}$ for $d\in2\Z_m$. Each diagonal meets every row
and column once and contains each symbol of its parity twice. Thus
$L_{C_m}=\bigsqcup_{j=0}^{M-1}\mathcal D_{2j}$ is a $2$-plex partition.
Each part induces a M\"obius ladder $M_m$~\cite{BGMM}. We seek $M$ rungs,
one per ladder, whose $2M$ endpoints induce a bipartite graph.

For $\gcd(M,6)=1$, the two near transversals in $\mathcal D_{2j}$
from~\cite{CK} leave precisely the pair
\[
  (2j-1,4j),\quad (2j-1+M,4j+M)\qquad(0\le j<M).
\]
Both $j\mapsto2j-1$ and $j\mapsto4j$ permute $\Z_M$, and the symbols $6j-1$
are distinct modulo $2M$. Thus only the ends of the same rung are adjacent.
For even $M$ this choice uses only even columns. For $3\mid M$ each
symbol used occurs on three rungs, giving a $K_6$.

We retain distinct columns for all $M$, allowing rows to repeat.
This distinction matters in \cref{oddker:lem:lift}\textup{(b)}. For a lift
from $Q=G/K\cong C_m$ through an odd-order normal subgroup $K$, let
$E_Q$ be the marked endpoints in $L_Q$ and $E_K$ the cells selected
in $L_K$ for the lifts of one part. The bound $m_C(E_Q)m_C(E_K)\le2$
forces $m_C(E_Q)=1$ when $m_C(E_K)=2$.

\goodbreak
\begin{lemma}\label{liftall:lem:base}
For $m=2M\ge2$, $\mathcal P(C_m,M)$ holds with distinct
marked columns. If $\gcd(M,6)=1$, the marked rows can also be distinct.
\end{lemma}

\begin{proof}
First identify the rungs. In $\mathcal D_d$ denote the cell
$(i,i+d+e;2i+d+e)$ by $(i,e)$, with $i\in\Z_m$ and $e\in\{0,1\}$.
The symbol $s$ gives $e\equiv s-d\pmod2$ and $i\equiv(s-d-e)/2\pmod M$.
Hence
\[
  (i,0)\xleftrightarrow{R}(i,1)\xleftrightarrow{C}(i+1,0),
  \qquad S(i,e)=\mathcal T_M(i,e)=(i+M,e).
\]
The alternating rim has length $2m$ and the symbol pairs are $m$
steps apart, giving $M_m$.

To use each column once, assign $j,j+M$ to $\mathcal D_{-2j}$ for
$0\le j<M$. In column $j$ the two candidates are
$v_{j,e}=(3j-e,j;4j-e)$, $e\in\{0,1\}$. A constant choice repeats
symbols when $M$ is even. For all $M$ write
\[
   2j=e_jM+q_j,\qquad e_j\in\{0,1\},\quad 0\le q_j<M,
\]
and mark the rung through $v_{j,e_j}$. Its symbol
$\sigma_j=4j-e_j\equiv2q_j-e_j\pmod{2M}$ recovers $j$ by
\[
  e_j\equiv\sigma_j\pmod2,\qquad
  q_j\equiv(\sigma_j+e_j)/2\pmod M,\qquad j=(e_jM+q_j)/2.
\]

It remains to bound the number of marked rungs meeting a row. Let $E$
be the set of endpoints and $Y=\{v\in E:0\le\rho_R(v)<M\}$, using
representatives in $[0,2M)$. Each rung meets $Y$ once. For $0\le a<M$
and $I_e=[eM/2,(e+1)M/2)\cap\Z$, $e=0,1$, we have
\[
  |\{v\in Y:\rho_R(v)=a\}|
    =\sum_{e=0}^1|\{j\in I_e:3j\equiv a+e\pmod M\}|.
\]
If $3\nmid M$, each summand is at most one. If $3\mid M$, only the
summand with $3\mid a+e$ can contribute. Its solutions are spaced
$M/3$ apart in an interval of length $M/2$, so there are at most two.
Thus $m_R(Y)\le2$. Since $m_C(Y)=m_S(Y)=1$ and $Y,\mathcal T_M Y$
share no row or column, \eqref{prelim:eq:paired-graph} gives the required
two-colouring of $E$.

Finally, if $\gcd(M,6)=1$, take $e=0$ for every $j$. The symbols $4j$
are distinct modulo $2M$ and $j\mapsto3j$ permutes $\Z_M$. This gives
one endpoint in each row as well as in each column.
\end{proof}

\section{Lifting through normal subgroups}
\label{liftall:sec}

In \cref{prelim:sec} we obtained a colouring from a partition
satisfying \cref{liftall:def}. In this section we give sufficient
conditions for lifting such a partition from $L_{G/K}$ to $L_G$,
where $K$ is a normal subgroup of odd order.

Denote the quotient map
$G\to Q=G/K$ and the induced map $L_G\to L_Q$ on cells by $\pi$.
Each block
\[
  \pi^{-1}(rK,Kc;rKc)=\{(rx,yc;rxyc):x,y\in K\}\qquad(r,c\in G)
\]
is a copy of $L_K$. Squaring on $K$ has inverse $x\mapsto x^{(|K|+1)/2}$,
so $\id_K$ is a complete mapping and $\chi(L_K)=|K|$.
When $\chi(L_Q)=|Q|+2$, the product bound of~\cite{GHM} gives
\[
  \chi(L_G)\le\chi(L_K)\chi(L_Q)=|G|+2|K|.
\]
To keep the number of extra colours at two, we lift the $2$-plexes
before colouring them. As in~\cite{Wanless}, partition each block into
transversals indexed by a common set $J$ of size $|K|$. The $j$th
\emph{lift} of a $2$-plex $\mathcal B$ of $L_Q$ takes the transversal
of index $j$ in each block above $\mathcal B$.

We first determine the components of a lift above a M\"obius ladder.
Following half the rim of $M_r$ and returning along a rung induces
a permutation of the fibre over the starting vertex. Its cycles
determine the components above $M_r$.

\goodbreak
\begin{lemma}\label{liftall:lem:components}
Let $r\ge2$ be even. Number the rim of $M_r$ by $v_i$, $i\in\Z_{2r}$,
so that $v_iv_{i+1}$ is a row edge for $i$ even and a column edge for $i$ odd.
Let the edges of a finite graph $\Lambda$ split into perfect matchings
$R,C,S$, viewed also as involutions, with $SR=RS$ and $SC=CS$.
Suppose $\xi\colon V(\Lambda)\twoheadrightarrow V(M_r)$ maps these
matchings to row edges, column edges and rungs, respectively.

Define $\omega\colon V(\Lambda)\to V(\Lambda)$ by $\omega p=Rp$
if $\xi(p)=v_i$ with $i$ even and $\omega p=Cp$ if $i$ is odd.
Then $F=S\omega^r$ restricts to a permutation of $\Omega=\xi^{-1}(v_0)$.
Each component meets $\Omega$ in the vertex set of a single $F$-cycle.
If the cycle has length $k$, the component
is isomorphic to $M_{rk}$ for $k$ odd and to
$\mathcal C_{rk}\cartprod K_2$ for $k$ even.
\end{lemma}

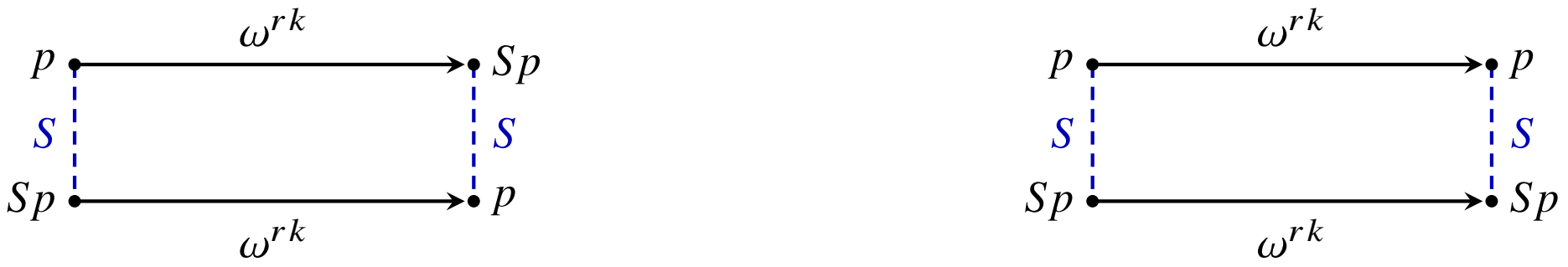
\begin{figure}[htbp]
  \centering
  \begin{minipage}[b]{0.47\textwidth}
    \centering
    \begin{tikzpicture}[font=\small,>=stealth]
      \coordinate (a) at (0,1.08);
      \coordinate (b) at (0,0);
      \coordinate (c) at (3.15,1.08);
      \coordinate (d) at (3.15,0);
      \draw[blue!70!black,thick,densely dashed] (a)--node[left] {$S$} (b)
                                               (c)--node[right] {$S$} (d);
      \draw[->,thick,shorten >=2pt] (a)--node[above] {$\omega^{rk}$} (c);
      \draw[->,thick,shorten >=2pt] (b)--node[below] {$\omega^{rk}$} (d);
      \fill (a) circle (1.4pt) node[left] {$p$};
      \fill (b) circle (1.4pt) node[left] {$Sp$};
      \fill (c) circle (1.4pt) node[right] {$Sp$};
      \fill (d) circle (1.4pt) node[right] {$p$};
    \end{tikzpicture}
    \par\smallskip
    (a) $k$ odd, $M_{rk}$.
  \end{minipage}\hfill
  \begin{minipage}[b]{0.47\textwidth}
    \centering
    \begin{tikzpicture}[font=\small,>=stealth]
      \coordinate (a) at (0,1.08);
      \coordinate (b) at (0,0);
      \coordinate (c) at (3.15,1.08);
      \coordinate (d) at (3.15,0);
      \draw[blue!70!black,thick,densely dashed] (a)--node[left] {$S$} (b)
                                               (c)--node[right] {$S$} (d);
      \draw[->,thick,shorten >=2pt] (a)--node[above] {$\omega^{rk}$} (c);
      \draw[->,thick,shorten >=2pt] (b)--node[below] {$\omega^{rk}$} (d);
      \fill (a) circle (1.4pt) node[left] {$p$};
      \fill (b) circle (1.4pt) node[left] {$Sp$};
      \fill (c) circle (1.4pt) node[right] {$p$};
      \fill (d) circle (1.4pt) node[right] {$Sp$};
    \end{tikzpicture}
    \par\smallskip
    (b) $k$ even, $\mathcal C_{rk}\cartprod K_2$.
  \end{minipage}
  \caption{The ends of a rung after $rk$ rim steps. Equal labels denote the same vertex.}
  \label{fig:lift-components}
\end{figure}

\begin{proof}
The matching above $v_iv_{i+1}$ maps the fibre over $v_i$ bijectively
to that over $v_{i+1}$. Thus $\omega$ is a permutation and each
$\omega$-cycle meets $\Omega$. Since $r$ is
even, $\omega$ uses the same matching at $p$ and $Sp$. Hence
$S\omega=\omega S$, and $S\omega^r$ maps $\Omega$ bijectively to itself.

Fix $p\in\Omega$. The neighbours of $q$ are $\omega q,\omega^{-1}q,Sq$,
so the component of $p$ consists of the vertices $S^\epsilon\omega^i p$
with $\epsilon\in\{0,1\}$ and $i\ge0$, as $\omega$ has finite order. Such a vertex projects to
$v_{i+\epsilon r}$ and hence lies in $\Omega$ precisely when $i=rj$
for some $j\ge0$ with $j\equiv\epsilon\pmod2$. These vertices are
exactly the $F^j(p)$, $j\ge0$.

Let $k$ be the length of the $F$-cycle of $p$. A return along the rim
to $\{p,Sp\}$ takes a multiple of $r$ steps. Since $Sp\notin\Omega$,
\[
  \omega^{rj}p=S^j F^j(p)\in\{p,Sp\}
  \iff F^j(p)=p\iff k\mid j.
\]
The first return is therefore to $S^kp$ after $rk$ steps
(\cref{fig:lift-components}). If $k$ is odd, the rim reaches $Sp$ after
$rk$ steps and first returns to $p$ after $2rk$. As $S$ commutes
with $\omega$, it pairs opposite vertices. If $k$ is even, every
return is to $p$, so $p$ and $Sp$ lie on disjoint cycles of length
$rk$, with $S$ joining corresponding vertices. Since $rk$ is even, only the ladders are
nonbipartite.
\end{proof}

We now describe the return permutation in terms of complete mappings
of $K$.
Fix an involution $z\in G$. As $|K|$ is odd, $\quotz=\pi(z)$ has order
two. Put $\mathcal T=\mathcal T_z$, $\quotT=\mathcal T_{\quotz}$ and
$\theta(x)=zxz^{-1}$ for $x\in K$, so $\theta^2=\id_K$.
Choose sections $s_R,s_C\colon Q\to G$ of $\pi$, so
$\pi s_R=\pi s_C=\id_Q$, subject to
\[
  s_R(1)=s_C(1)=1,\qquad
  s_R(b\quotz)=s_R(b)z,\qquad s_C(\quotz c)=zs_C(c)
  \qquad(b,c\in Q).
\]
The pairs $\{b,b\quotz\}$ partition $Q$, as do the pairs $\{c,\quotz c\}$.
For rows and columns separately, choose a representative of one coset
in each pair, using $1_G$ for $1_Q$. The displayed identities then
determine the other representative.

Above $v=(b,c;bc)$ use coordinates $x,y\in K$. Since $xz=z\theta(x)$
and $zy=\theta(y)z$, the cell and its mate are
\begin{align}
  (v,x,y)&=\bigl(s_R(b)x,\ y s_C(c);\ s_R(b)xy s_C(c)\bigr),\label{oddker:eq:product}\\
  \mathcal T(v,x,y)&=(\quotT v,\theta x,\theta y).\label{oddker:eq:involution}
\end{align}
A transversal in this block is the graph of a complete mapping $\Phi_v$
of $K$. Its $\mathcal T$-image is the graph of $\theta\Phi_v\theta$
above $\quotT v$.

\goodbreak
\begin{lemma}\label{oddker:lem:block}
Let $\mathcal B\subseteq L_Q$ be a $\quotT$-invariant $2$-plex and
let $\Phi_v$, $v\in\mathcal B$, be complete mappings of $K$ satisfying
\begin{equation}\label{oddker:eq:equivariant}
  \Phi_{\quotT v}\theta=\theta\Phi_v.
\end{equation}
Then $\widetilde{\mathcal B}=\{(v,x,\Phi_v(x)):v\in\mathcal B,\ x\in K\}$
is a $\mathcal T$-invariant $2$-plex. The projection $\pi$ preserves
each matching, so the preimage in $\Gamma(\widetilde{\mathcal B})$ of
each bipartite component of $\Gamma(\mathcal B)$ is bipartite.
\end{lemma}

\begin{proof}
As $x$ varies, $\Phi_v(x)$ and $x\Phi_v(x)$ each run through $K$ once.
By \eqref{oddker:eq:product} the graph above $v$ therefore meets each
row, column and symbol above the corresponding quotient label once.
Each label thus occurs twice in the lift, which is $\mathcal T$-invariant
by \eqref{oddker:eq:involution} and~\eqref{oddker:eq:equivariant}.

Fix $v\in\mathcal B$ and $x\in K$. The column neighbour lies above
$Cv$ and has the same column label $\Phi_v(x)$. Its row label is
therefore $\Phi_{Cv}^{-1}(\Phi_v(x))$. Since $R$ preserves $x$ and
$S=\mathcal T$, we have
\begingroup
\setlength{\abovedisplayskip}{2pt plus 3pt minus 2pt}
\setlength{\belowdisplayskip}{\abovedisplayskip}
\setlength{\jot}{.875pt}
\[
  \begin{aligned}
    R\bigl(v,x,\Phi_v(x)\bigr)
      &=\bigl(Rv,x,\Phi_{Rv}(x)\bigr),\\
    C\bigl(v,x,\Phi_v(x)\bigr)
      &=\bigl(Cv,\Phi_{Cv}^{-1}(\Phi_v(x)),\Phi_v(x)\bigr),\\
    S\bigl(v,x,\Phi_v(x)\bigr)
      &=\bigl(\quotT v,\theta(x),\theta(\Phi_v(x))\bigr).
  \end{aligned}
\]
\endgroup
Hence $\pi(Du)=D(\pi(u))$ for $D\in\{R,C,S\}$, and any two-colouring
of a quotient component pulls back to its preimage.
\end{proof}

In \cref{oddker:lem:block}, suppose further that $\mathcal B$
satisfies \cref{liftall:def}\textup{(i)}.
Number the rim of its nonbipartite component $M_r$ from $v_0$ with
$v_1=Rv_0$. Then \cref{liftall:lem:components} applies to the preimage
of $M_r$ in $\Gamma(\widetilde{\mathcal B})$,
since $S=\mathcal T$ commutes with $R$ and $C$.
The lift has exactly one nonbipartite component if and only if the
return permutation on the fibre above $v_0$ has exactly one odd cycle.

To prescribe the return permutation, use complete mappings $f_0,f_1$ of $K$
on the first half of the rim, taking $\Phi_{v_1}=f_1$ and
$\Phi_{v_i}=f_0$ for $0\le i<r$, $i\ne1$. Parametrise the fibre by
\[
  \iota\colon K\longrightarrow\widetilde{\mathcal B}\cap\pi^{-1}(v_0),
  \qquad x\longmapsto(v_0,x,f_0(x)).
\]
Write $\omega^i\iota(x)=(v_i,x_i,y_i)$ for $0\le i\le r$.
The first row edge gives $x_1=x$ and $y_1=f_1(x)$. We claim that
$y_{i+1}=y_i$ for $1\le i<r$. If $i$ is odd, the step from $v_i$
to $v_{i+1}$ follows a column edge and preserves $y_i$. This covers
$r=2$. If $i$ is even, then $2\le i\le r-2$.
Both ends of the row edge use $f_0$, so
$y_{i+1}=f_0(x_{i+1})=f_0(x_i)=y_i$. Thus $y_r=y_1$.
Since $v_r=\quotT v_0$, \eqref{oddker:eq:equivariant} gives
\[
  (\theta f_0\theta)(x_r)=y_r=f_1(x).
\]
The rung sends $x_r$ to $\theta x_r$, giving the return formula
\[
  S\omega^r\iota(x)=\iota\bigl((f_0^{-1}\theta f_1)(x)\bigr).
\]

\begin{definition}\label{oddker:def:data}
Let $K$ have odd order, let $\theta\in\operatorname{Aut}(K)$ satisfy
$\theta^2=\id_K$ and let $J$ be a set of size $|K|$.
For $j\in J$ take maps $f_{0,j},f_{1,j}\colon K\to K$
and $\gamma_j\in K$. Put $c_j=f_{0,j}(\gamma_j)$ and $\sigma_j=\gamma_j c_j$.
The family $(f_{0,j},f_{1,j},\gamma_j)_{j\in J}$ gives \emph{lifting data}
for $(K,\theta)$ if the following hold.
\begin{enumerate}[label=\textup{(\roman*)}]
\item Each $f_{e,j}$, $e\in\{0,1\}$, $j\in J$, is a complete mapping of $K$.
\item For $e\in\{0,1\}$ and $x\in K$, $\{f_{e,j}(x):j\in J\}=K$.
\item Each permutation $F_j=f_{0,j}^{-1}\theta f_{1,j}$ has exactly one
odd cycle, containing $\gamma_j$.
\item $\{\gamma_j:j\in J\}=\{c_j:j\in J\}=\{\sigma_j:j\in J\}=K$.
\end{enumerate}
\end{definition}

By (i) and (ii), for each $e$ the graphs of $f_{e,j}$ partition $L_K$
into transversals, since $|J|=|K|$. Selecting one cell from each graph
for $e=0$ gives
\[
  E_K=\{(\gamma_j,c_j;\sigma_j):j\in J\},\qquad |E_K|=|K|.
\]
Condition (iv) says that $E_K$ is itself a transversal. We can sometimes
allow repeated rows or columns.

\goodbreak
\begin{lemma}\label{oddker:lem:lift}
Let $K\trianglelefteq G$ have odd order, $Q=G/K$, $z\in G$ an involution
and $\theta(x)=zxz^{-1}$ for $x\in K$. Suppose $L_Q$ is partitioned
into $\quotT$-invariant $2$-plexes satisfying \cref{liftall:def}\textup{(i)}.
In each nonbipartite component mark a rung and choose one endpoint as
the starting vertex for all lifts of that part. Let $E_Q$ consist of
both ends of all marked rungs.

Fix a single family $(f_{0,j},f_{1,j},\gamma_j)_{j\in J}$ for $(K,\theta)$
with $|J|=|K|$ satisfying \cref{oddker:def:data}\textup{(i)--(iii)}.
Each part lifts to $|K|$ disjoint $\mathcal T$-invariant $2$-plexes
satisfying \cref{liftall:def}\textup{(i)}, each with a marked rung above
the chosen one. Together the lifts partition $L_G$.

If $\Gamma(E_Q)$ is bipartite, this partition gives $\mathcal P(G,z)$
for any choice of starting vertices in either of the following cases.
\begin{enumerate}[label=\textup{(\alph*)},ref=\alph*]
\item \Cref{oddker:def:data}\textup{(iv)} holds.
\item The $\sigma_j$ are distinct and
\[
  m_R(E_Q)m_R(E_K)\le2,\qquad m_C(E_Q)m_C(E_K)\le2.
\]
\end{enumerate}
The marked columns are distinct if $m_C(E_Q)=m_C(E_K)=1$.
For $Q=C_2$ we may mark the rung through $(1_Q,1_Q;1_Q)$ and start
there. The $j$th lifted rung then
joins $(\gamma_j,c_j;\sigma_j)$ to its $\mathcal T$-mate.
In this case (b) allows $m_R(E_K)=m_C(E_K)=2$.
\end{lemma}

\begin{proof}
Fix a part $\mathcal B$ and number its ladder $M_r$ as above from the
chosen endpoint $v_0$. Since $\quotT v_i=v_{i+r}$, we can extend
$\{v_0,\ldots,v_{r-1}\}$ to a set $U$ meeting each $\quotT$-pair of
$\mathcal B$ once. For $v\in U$ and $j\in J$ put
\[
  \Phi_{v,j}=
  \begin{cases}
    f_{1,j},&v=v_1,\\
    f_{0,j},&v\ne v_1,
  \end{cases}
  \qquad \Phi_{\quotT v,j}=\theta\Phi_{v,j}\theta.
\]
Conjugation by $\theta$ preserves complete mappings, since
$x(\theta f\theta)(x)=\theta((\theta x)f(\theta x))$. Thus (i) of
\cref{oddker:def:data} and \cref{oddker:lem:block} give a
$\mathcal T$-invariant $2$-plex
\[
  \mathcal B_j=\{(v,x,\Phi_{v,j}(x)):v\in\mathcal B,\ x\in K\}.
\]
Applying (ii) at $x$ and $\theta x$ shows that the graphs partition
both blocks above each pair $v,\quotT v$. Hence
$\pi^{-1}(\mathcal B)=\bigsqcup_{j\in J}\mathcal B_j$.

Write $\iota_j(x)=(v_0,x,f_{0,j}(x))$. The return calculation preceding
\cref{oddker:def:data} gives $S\omega^r\iota_j=\iota_j F_j$.
By (iii) the unique odd cycle of $F_j$ contains $\gamma_j$.
If its length is $k$, then by \cref{liftall:lem:components} the
component of $\iota_j(\gamma_j)$
is $M_{rk}$, and the even cycles give bipartite prisms.
All other quotient components have bipartite preimages by
\cref{oddker:lem:block}, proving \cref{liftall:def}\textup{(i)}.

For $v_0=(b,c;bc)$ mark the rung through
\begin{equation}\label{oddker:eq:selected}
  \iota_j(\gamma_j)=\bigl(s_R(b)\gamma_j,\ c_j s_C(c);\ s_R(b)\sigma_j s_C(c)\bigr).
\end{equation}
Let $E_G$ consist of all marked endpoints. For each $v\in E_Q$,
$E_G\cap\pi^{-1}(v)$ is a copy of $E_K$ with relabelled rows, columns
and symbols, by \eqref{oddker:eq:selected} and its $\mathcal T$-image.
A $D$-label $g$ can occur only above cells with $D$-label $\pi(g)$, so
\[
  m_D(E_G)\le m_D(E_Q)m_D(E_K)\qquad(D\in\{R,C,S\}).
\]
In particular this proves the assertion about distinct columns.

Suppose $\Gamma(E_Q)$ is bipartite. In (a) each copy of $E_K$ is
independent, so adjacent cells of $E_G$ project to adjacent cells of
$E_Q$ and a two-colouring pulls back.

For (b), note that three occurrences of any label in $E_Q$ would
give a triangle. As $m_S(E_K)=1$ and each rung has a common symbol,
\[
  m_S(E_G)=2,\qquad m_R(E_G),m_C(E_G)\le2.
\]
If $m_R(E_Q)=m_C(E_Q)=2$, the product bounds force
$m_R(E_K)=m_C(E_K)=1$, so $E_K$ is a transversal and (a) applies.

Otherwise write $\{D,D'\}=\{R,C\}$ with $m_{D'}(E_Q)=1$.
Choose $B\subseteq Q$ with $Q=B\sqcup B\quotz$ if $D=R$ and
$Q=B\sqcup\quotz B$ if $D=C$. Put
\[
  Y=\{u\in E_G:\rho_D(\pi u)\in B\}.
\]
Each marked rung has one end in $Y$ and one in $\mathcal T Y$. These sets
have disjoint $D$-labels by construction and disjoint $D'$-labels
because their projections are disjoint and $m_{D'}(E_Q)=1$.
As $\mathcal T$ preserves symbols, $2m_S(Y)=m_S(E_G)=2$.
Now \eqref{prelim:eq:paired-graph} gives the required two-colouring.

For $Q=C_2$, the whole table is a $2$-plex with graph $M_2=K_4$.
The rung through $(1_Q,1_Q;1_Q)$ has distinct rows and columns, so
both product bounds allow multiplicity two in $E_K$. Its lifted
endpoints follow from \eqref{oddker:eq:selected} and $s_R(1)=s_C(1)=1$.
\end{proof}

An ordering $(h_i)_{i\in\Z_n}$ of $H$, $n=|H|$, is \emph{harmonious} if
$\{h_i h_{i+1}:i\in\Z_n\}=H$. The $n$-cycle $q(h_i)=h_{i+1}$ is then
a complete mapping, called \emph{harmonious}. We adapt~\cite{Harmonious} to
combine lifting data so that one circuit of the odd quotient cycle induces
the prescribed return map on the subgroup.

\goodbreak
\begin{lemma}\label{oddker:lem:composition}
Let $|H|$ be odd, $\theta\in\operatorname{Aut}(H)$, $\theta^2=\id_H$
and $K\trianglelefteq H$ with $\theta(K)=K$. Let $\quottheta$ be the
induced automorphism $hK\mapsto\theta(h)K$ of $H/K$.
If $(K,\theta|_K)$ and $(H/K,\quottheta)$ have lifting data, then so
does $(H,\theta)$.
\end{lemma}

\begin{proof}
Put $Q=H/K$ and $\tau=\theta|_K$. Choose representatives $s(a)\in a$
for $a\in Q$ with $\theta(s(a))=s(\quottheta a)$. On a pair of
interchanged cosets choose one representative and its $\theta$-image.
Each fixed coset has odd size and thus contains a fixed point of $\theta$.

Let $J_Q,J_K$ index the two families. For each index in
$J_Q\times J_K$, a set of size $|H|$, take the corresponding triples
$(g_0,g_1,a_*)$ on $Q$ and $(f_0,f_1,\gamma)$ on $K$. Put
\[
  u_{0,a}=f_0,\qquad
  u_{1,a}=\begin{cases}
     f_1,&a=a_*,\\
     \tau f_0\tau,&a\ne a_*,
  \end{cases}
  \qquad D_e(s(a)x)=u_{e,a}(x)s(g_e(a))
\]
for $a\in Q$, $x\in K$ and $e\in\{0,1\}$. We claim that the triples
$(D_0,D_1,s(a_*)\gamma)$ give lifting data on $H$.

For $h=s(a)x$ we have $hD_e(h)=s(a)xu_{e,a}(x)s(g_e(a))$.
Since $u_{e,a}$ is a complete mapping, $D_e(h)$ and $hD_e(h)$
run once through the cosets $g_e(a)$ and $ag_e(a)$ as $x$ varies.
Both cosets run through $Q$ as $a$ varies, proving (i).
For (ii), prescribe $D_e(s(a)x)=ys(b)$ with $y\in K$, $b\in Q$.
The equation $g_e(a)=b$ fixes the quotient index and hence $a_*$.
Then $u_{e,a}(x)=y$ fixes the subgroup index by (ii) on $K$, since
$\tau f_0\tau(x)=y$ is equivalent to $f_0(\tau x)=\tau y$.

Put $F_Q=g_0^{-1}\quottheta g_1$, $F_K=f_0^{-1}\tau f_1$ and
$F_H=D_0^{-1}\theta D_1$. As $D_0^{-1}(ys(b))=s(g_0^{-1}(b))f_0^{-1}(y)$,
\[
  F_H(s(a)x)=s(F_Q(a))\,(f_0^{-1}\tau u_{1,a})(x)
    =\begin{cases}
       s(F_Q(a))F_K(x),&a=a_*,\\
       s(F_Q(a))\tau x,&a\ne a_*.
     \end{cases}
\]
Let $s(a)y$ have odd period $n$ under $F_H$, where $a\in Q$ and $y\in K$.
Then $F_H^n(s(a)y)=s(a)y$ implies $F_Q^n(a)=a$, so the $F_Q$-cycle of $a$
has length $\ell\mid n$. Hence it is the unique odd $F_Q$-cycle and
contains $a_*$. With $h_*=s(a_*)$, the first return to $h_*K$ is
\[
  F_H^\ell(h_*x)=h_*\tau^{\ell-1}(F_K(x))=h_*F_K(x)\qquad(x\in K).
\]
Thus the $F_H$-cycles meeting $h_*K$ correspond to the $F_K$-cycles
with lengths multiplied by $\ell$. Exactly one is odd and contains
$h_*\gamma$, proving (iii).

Finally, with $b_*=g_0(a_*)$ the selected cell is
\[
  \bigl(s(a_*)\gamma,\ f_0(\gamma)s(b_*);\ s(a_*)\gamma f_0(\gamma)s(b_*)\bigr).
\]
By (iv) on $Q$, each of $a_*,b_*,a_*b_*$ runs through $Q$ once
as the quotient index varies.
For each quotient index, (iv) on $K$ gives every label in the
corresponding cosets once, proving (iv) on $H$.
\end{proof}

We conclude this section with a special case of
\cref{oddker:lem:lift} in which the quotient has order two and the
complete mappings are right translations.
Let $G=H\rtimes_\theta\langle z\rangle$, with $|H|$ odd and $|z|=2$,
where $\theta(h)=zhz^{-1}$ for $h\in H$.
For $K=H$ and $Q=G/H\cong C_2$, put $\quotz=zH$. Suppose
$H^\theta=\{y\in H:\theta(y)=y\}$ is cyclic of order $h$.
For each $j$ in a set $J$ of size $|H|$, choose $x_j,c_j\in H$ and a generator
$s_j$ of $H^\theta$ ($s_j=1_H$ if $h=1$). Put $E_H=\{(x_j,c_j;x_jc_j):j\in J\}$.
For \cref{oddker:lem:lift}\textup{(b)} we require a family satisfying
\cref{oddker:def:data}\textup{(i)--(iii)} with the prescribed cells.
The multiplicity conditions here are $m_S(E_H)=1$ and
$m_R(E_H),m_C(E_H)\le2$.

Fix $j$ and omit its subscript. Right translations $f_0(y)=yA$,
$f_1(y)=yB$ are complete mappings because squaring permutes $H$.
With $\gamma=x$, the selected cell is $(x,c;xc)$ precisely when
$xA=c$. Under this condition, $F=f_0^{-1}\theta f_1$ sends $x$ to
$sx$ if and only if $\theta(xB)=f_0(sx)=sc$. Since $\theta(s)=s$
and $\theta^2=\id_H$, we may take
\begin{equation}\label{affine:eq:F}
  \begin{aligned}
    A&=x^{-1}c,\qquad B=x^{-1}s\theta(c),\\
    f_0(y)&=yA,\qquad f_1(y)=yB,\qquad \gamma=x,\\
    F(yx)&=\theta(yxB)A^{-1}=\theta(y)sx\qquad(y\in H).
  \end{aligned}
\end{equation}
For $n\ge0$ we have $F^n(yx)=\theta^n(y)s^nx$. On an $F$-cycle of
length $k$, the $F^2$-cycles have length $k/\gcd(k,2)=|s^2|=h$,
since $F^2(yx)=ys^2x$ and $h$ is odd. Thus $k\in\{h,2h\}$.
Since $F^h(yx)=\theta(y)x$, the points of period $h$ are precisely
those in $H^\theta x$.
They form the single cycle $(x,sx,\ldots,s^{h-1}x)$, proving
\cref{oddker:def:data}\textup{(iii)}.

With the subscripts restored in~\eqref{affine:eq:F}, it suffices to
choose $x_j,c_j,s_j$ so that
\begin{equation}\label{lift:eq:translations}
  \{A_j:j\in J\}=\{B_j:j\in J\}=\{x_jc_j:j\in J\}=H,\qquad
  m_R(E_H),m_C(E_H)\le2.
\end{equation}
For fixed $y\in H$, the maps $j\mapsto yA_j$ and $j\mapsto yB_j$
are then bijections from $J$ to $H$, as required by
\cref{oddker:def:data}\textup{(ii)}. The symbols $x_jc_j$ are
distinct since $|J|=|H|$. Starting at $v_0=(1_Q,1_Q;1_Q)$,
\cref{oddker:lem:lift}\textup{(b)} gives $\mathcal P(G,z)$ with
$E_G=E_H\sqcup\mathcal T_z E_H$. The two sets use columns in disjoint
cosets $H,zH$, so $m_C(E_G)=m_C(E_H)$.

Since $Rv_0=(1_Q,\quotz;\quotz)$ and $s_C(\quotz)=z$,
\eqref{oddker:eq:product} gives columns $yA_j$ and $yB_jz$ in
row $y\in H$ of the $j$th part. Row $yz$ contains their
$\mathcal T_z$-mates. The return permutation has one $h$-cycle
and $(|H|-h)/(2h)$ cycles of length $2h$. By
\cref{liftall:lem:components} with $r=2$, each part induces
\[
  M_{2h}\ \sqcup\
  \bigsqcup_{i=1}^{(|H|-h)/(2h)}(\mathcal C_{4h}\cartprod K_2).
\]

\section{Cyclic normal subgroups}\label{cy:sec}

The aim of this section is to prove \cref{full:thm:allodd} when $H$ is a
nontrivial cyclic $3$-group. For $|H|\ge9$ we apply
\cref{oddker:lem:lift}\textup{(b)} to the partition of $L_{G/H}$
given by \cref{liftall:lem:base}. This allows us to select two cells in the same column of $L_H$.
On the other hand, if $|H|=3$ then all three cells selected by this
construction lie in the same column. For $|H|=3$ and $[G:H]\ge4$
we use pairs of consecutive diagonals of $L_G$ with its rows reordered
to construct the $2$-plexes. For $|H|=3$, $[G:H]=2$ and $G\not\cong S_3$
we have $G\cong C_6$, so \cref{liftall:lem:base} applies.

\begin{theorem}\label{cy:thm:base}
Let $G=H\rtimes\langle a\rangle$, where $H$ is a nontrivial cyclic $3$-group
and $m=|a|\ge2$ is a power of two. Put $z=a^{m/2}$.
If $G\not\cong S_3$, then $\mathcal P(G,z)$ holds.
\end{theorem}

Identify $H$ with $\Z_{3^\nu}$, $\nu\ge1$. Conjugation by $a$ is
multiplication by a unit $\varepsilon$ of order dividing
$\gcd(m,2\cdot3^{\nu-1})=2$. Hence
$3^\nu\mid(\varepsilon-1)(\varepsilon+1)$ for any integer representative
of $\varepsilon$. At most one factor is divisible by $3$, so
$\varepsilon=\pm1$ and $z$ acts by multiplication by $\varepsilon^{m/2}$.

We need a selection with pairwise distinct rows and pairwise distinct symbols, such that each column contains at most two cells. We work with arbitrary odd $t$ since
\cref{invbridge:lem:cpxs3} will use $t=3p$.
For an additive abelian group $A$, write $I_A$ or $I$ for the identity
map and take sums and differences of maps pointwise.
When $|A|$ is odd, $x/2$ denotes the unique $y\in A$ with $2y=x$.

Use the right translations in~\eqref{affine:eq:F} with $H=K=\Z_t$, $J=K$ and
$\theta=\pm I$, where $t\ge1$ is odd. Write $A_j,B_j$ for the two shifts
and $(x_j,c_j;x_j+c_j)$ for the selected cell. Index by $A_j=c_j-x_j=j$
and prescribe $x_j+c_j=f(j)$ for a permutation $f$ of $K$. Since
$2x_j=f(j)-j$, the rows are distinct precisely when $f-I$ is bijective.
For such an $f$ put
\begin{equation}\label{oddker:eq:cyclic-data}
  x_j=(f(j)-j)/2,\qquad c_j=(f(j)+j)/2,\qquad s_j=(1+\theta(1))/2\quad(j\in J).
\end{equation}
Here $0,1$ are residue classes modulo $t$. By \eqref{affine:eq:F},
$B_j=-x_j+s_j+\theta(c_j)$, so
\[
  (K^\theta,s_j,B_j)=
  \begin{cases}
    (K,1,j+1),&\theta=I,\\
    (\{0\},0,-f(j)),&\theta=-I.
  \end{cases}
\]
The two cases agree for $t=1$. In both, $s_j$ generates $K^\theta$
and the $B_j$ run through $K$. Since $2c_j=f(j)+j$,
\[
  m_R(E_K)=m_S(E_K)=1,\qquad
  m_C(E_K)=b_f:=\max_{y\in K}|\{j\in K:f(j)+j=y\}|.
\]

Let $K\trianglelefteq G$ be cyclic of odd order $t$ and let an involution
$z\in G$ act on $K$ by $\theta=\pm I$. The same family satisfies
\cref{oddker:def:data}\textup{(i)--(iii)}, and \textup{(iv)} holds if and
only if $b_f=1$. If $Q=G/K$ has a partition as in \cref{oddker:lem:lift}
with $\Gamma(E_Q)$ bipartite and $m_C(E_Q)=1$, the bounds in (b) reduce
to $m_R(E_Q)\le2$ and $b_f\le2$.

Shokri and Akbari~\cite{SA2026} construct, for odd $t\ge5$, a permutation
$\psi$ of $\Z_t$ for which both $\psi\pm I$ have fibres of size at most
two. We require $f-I$ to be bijective. For odd $t\ge5$, take the
$t$ nonattacking queens $(i,g_i)$ on the torus $\Z_t\times\Z_{2t}$
from~\cite{Cairns}, one in each row $i\in\Z_t$. Put $\bar g(i)=g_i\bmod t$.
Since the diagonal steps are $(1,\pm1)$ and $t\mid2t$, two queens in
distinct rows $i,j$ share a diagonal precisely when
$g_i-g_j\equiv\pm(i-j)\pmod t$. Thus
$X=(\bar g+I)/2$ and $Y=(\bar g-I)/2$ permute $\Z_t$. For
$f=Y\circ X^{-1}$,
\[
   (f-I)(X(i))=-i,\qquad (f+I)(X(i))=\bar g(i)\qquad(i\in\Z_t).
\]
This gives the required bijection and $b_f\le2$, since the $g_i$ are
distinct modulo $2t$. The following construction also maximises the
number of distinct sums.

\begin{lemma}\label{cy:lem:f}
For odd $t\ge1$,
\[
  \max_{f,\,f-I\in\operatorname{Sym}(\Z_t)}
     |\operatorname{im}(f+I)|
  =\begin{cases}
       t,&3\nmid t,\\
       t-2,&3\mid t.
   \end{cases}
\]
Moreover, if $3\mid t$ and $t\ge9$, equality is attained with two values
of $f+I$ of multiplicity two and $t-4$ of multiplicity one.
\end{lemma}

\begin{proof}
For $3\nmid t$ take $f=-2I$, so $f-I=-3I$ and $f+I=-I$ are permutations.

Let $t=3s$ and let $f,f-I$ permute $\Z_t$. Choosing one cell $(x,f(x))$
per distinct sum gives nonattacking queens on the torus $\Z_t\times\Z_t$, whence
$|\operatorname{im}(f+I)|\le t-2$~\cite{Monsky,SchludeSpecker}.
For a direct proof put $\mu(y)=|\{x:f(x)+x=y\}|-1$ for $y\in\Z_t$.
Then $\sum_y\mu(y)=0$. With representatives $0,\ldots,t-1$, we use
$(f(x)+x)^2=2f(x)^2+2x^2-(f(x)-x)^2$ as in Hurwitz's argument
recorded in~\cite{Polya} to obtain
\[
  \begin{aligned}
    \sum_y y\mu(y)&\equiv\sum_x x\equiv0\pmod t,\\
    \sum_y y^2\mu(y)&\equiv2\sum_x x^2=s(t-1)(2t-1)\equiv s\pmod t.
  \end{aligned}
\]
The second congruence rules out a permutation. If only $a$ were
missing, a single value $b\ne a$ would occur twice and the first
congruence would give $b\equiv a\pmod t$. Thus at least two sums are missing.

To attain the bound, start with $f(x)=-2x$. The difference
$x-f(x)=3x$ is constant on $\{x,x+s,x+2s\}$. We change it by
$-1,0,1$ in some order on each such triple. Put $h=(t+1)/2$ and write
$\mathbf1_A$ for the indicator of a set $A$. Define
$\delta\colon\Z_t\to\{-1,0,1\}$ by
\[
  \mathcal I_0=\{0,\ldots,s-1\},\qquad \mathcal I_1=\mathcal I_0+h,\qquad
  \delta=\mathbf1_{\mathcal I_0}-\mathbf1_{\mathcal I_1}.
\]
Since the intervals are disjoint, $\tau(x)=x+h\delta(x)$ interchanges
$x$ and $x+h$ for $x\in\mathcal I_0$ and fixes every point outside
$\mathcal I_0\cup\mathcal I_1$. Thus
\[
  f(x)=-2\tau(x)=-2x-\delta(x)
\]
defines a permutation. Each of $\mathcal I_0,\mathcal I_1$ and the
complement of their union meets every residue class modulo $s$ once.
For $a\in\{-1,0,1\}$, $x\mapsto x-f(x)=3x+a$ therefore maps
$\{x:\delta(x)=a\}$ bijectively onto $3\Z_t+a$. These cosets partition
$\Z_t$, so $f-I$ is bijective.

In the list $-f(x)-x=x+\delta(x)$ the two shifts replace $0$ by $s$
and $h+s-1$ by $h-1$. Negating modulo $t$ gives
\[
  \mu=\mathbf1_{\{2s\}}+\mathbf1_{\{h\}}-\mathbf1_{\{0\}}-\mathbf1_{\{h-s\}},
  \qquad 0<h-s<h\le2s<t.
\]
Hence $f+I$ omits precisely $0$ and $h-s$. For $s=1$, the value $h=2s$
occurs three times. For $s\ge3$, the values $h$ and $2s$ occur twice
each and the remaining $t-4$ values in the image occur once.
\end{proof}

For odd $s\ge3$ let $t,h,f$ be as above.
The columns $s-f(j+h)\bmod t$ in rows $0\le j<t$ give the placement
of Kines~\cite{Kines}. Indeed, $s-f(j+h)\equiv2j+s+1+\delta(j+h)\pmod t$,
where $\delta(j+h)$ takes the values $-1,0,1,0$ on successive intervals
of lengths $s,(s-1)/2,s,(s+1)/2$. Equivalently, cut $(2j\bmod t)_{j=0}^{t-1}$
before indices $(s+1)/2,h,2s$ and reverse the order of the blocks.

By \cref{cy:lem:f}, the bound $b_f\le2$ is attainable with $f,f-I$
bijective for every odd $t$ except $t=3$. In that case $f+I$ is constant,
so the three cells in~\eqref{oddker:eq:cyclic-data} lie in one column
and violate \cref{oddker:lem:lift}\textup{(b)}.

Suppose $|H|=3$. For $m=2$ and $G\not\cong S_3$ we shall use
\cref{liftall:lem:base}. For the rest of the construction let $m=2^r$ with $r\in\Z$, $r\ge2$.

Put $M=m/2$ and $N=3m$. In $G=\Z_3\rtimes_\varepsilon\Z_m$ we have
\[
  (v,i)(w,j)=(v+\varepsilon^iw,i+j),\qquad z=(0,M).
\]
We relabel row $(\varepsilon^ih,i)$ by $(h,i)$ and keep the column labels.
The entry in column $(c,j)$ is then $(\varepsilon^i(h+c),i+j)$.
For $(d,k)\in2\Z_m\times\Z_3$, let $\mathcal D_{d,k}$ consist of the cells
with $(c-h,j-i)=(k,d)$ or $(k+1,d+1)$. In the original coordinates
these cells are
\begin{equation}\label{cy:eq:plex}
  \bigl((\varepsilon^ih,i),\ (h+k+e,i+d+e);\ (\varepsilon^i(2h+k+e),2i+d+e)\bigr),
  \qquad e=0,1,
\end{equation}
as $(h,i)$ ranges over $\Z_3\times\Z_m$.

\begin{lemma}\label{cy:lem:plex}
The $N/2$ sets $\mathcal D_{d,k}$ partition $L_G$ into $\mathcal T_z$-invariant
$2$-plexes for $z=(0,M)$. Each induces $M_N$ with symbol edges as rungs.
\end{lemma}

\begin{proof}
We first compare positions with those in $L_{C_N}$. Under the Chinese
remainder isomorphism
\[
  \Z_N\longrightarrow\Z_3\times\Z_m,\qquad x\longmapsto(x\bmod3,x\bmod m),
\]
$2\Z_N$ maps onto $\Z_3\times2\Z_m$ and $N/2$ maps to $(0,M)$.
Let $d_*\in2\Z_N$ correspond to $(k,d)$. In the relabelled row coordinates,
$(c-h,j-i)=(k+e,d+e)$ in~\eqref{cy:eq:plex} corresponds to $d_*+e$ for $e=0,1$.
Thus $\mathcal D_{d,k}$ occupies the same positions as the pair of
diagonals $\mathcal D_{d_*}$ used in \cref{liftall:lem:base}.
This gives the partition and the alternating rim.

It remains to identify the symbol pairs. For $u=2i+d+e$ in $\Z_m$ we have
$\lfloor(u-d)/2\rfloor\equiv i\pmod M$ for any integer representatives
of $u,d$, since $e\in\{0,1\}$. As $M$ is even, $\varepsilon^M=1$, so
\[
  \phi_d\colon\Z_3\times\Z_m\longrightarrow\Z_3\times\Z_m,\qquad
  (v,u)\longmapsto\bigl(\varepsilon^{\lfloor(u-d)/2\rfloor}v,u\bigr)
\]
is well defined and $\phi_d^2=I$. It sends the cyclic symbol
$(2h+k+e,u)$ to the symbol in~\eqref{cy:eq:plex}. Hence the symbol
matching is unchanged and the graph is $M_N$. Since $\mathcal T_z$
adds $(0,M)$ to both row and column, it exchanges the ends of each rung.
\end{proof}

The relabelling $\phi_d$ may depend on $d$. To compare symbols across
parts, we therefore mark the rungs in the coordinates of~\eqref{cy:eq:plex}.

\goodbreak
\begin{lemma}\label{cy:lem:selected-pairs}
For each of \textup{(i)} and \textup{(ii)} below, one can mark a rung
in each $\mathcal D_{d,k}$ so that the set $E$ of all marked endpoints
has the indicated property.
\begin{enumerate}[label=\textup{(\roman*)}]
\item $\Gamma(E)\cong\bigsqcup_{x=0}^{M-1}(P_3\cartprod K_2)$.
\item $m_C(E)=1$ and $\Gamma(E)\cong\bigsqcup_{x=0}^{M-1}(\mathcal C_4\sqcup K_2)$.
\end{enumerate}
In either case $E$ splits into two partial transversals of size $3M=N/2$.
\end{lemma}

\begin{proof}
Each rung uses two rows $(h,i),(h,i+M)$ and two columns $(c,j),(c,j+M)$.
Two rungs sharing a row therefore share both rows, and likewise for
columns. We shall use the same $M$ row pairs for $k=0,1$ and different
ones for $k=2$.

Put $m_0=M/2$. For $x\in\Z_M$ write its representative $0\le x<M$ as
$x=q+bm_0$, $0\le q<m_0$, $b\in\{0,1\}$. For $k=0,1$, take
$d=2x$, $e=b$ and $(c,j)=(k,3x)$ in~\eqref{cy:eq:plex}. Then
$(h,i)=(-b,x-b)$ and the second symbol coordinate is $4x-b=4q-b$
in $\Z_m$. For $k=2$ we shift the row and column to increase this
coordinate by two, separating the symbols modulo four.

For (i) take $(h_*,i_*)=(1,1)$, and for (ii) take $(h_*,i_*)=(0,m_0)$.
Let $\tau=1$ for $k=2$ and $\tau=0$ otherwise. Mark the rung
$E_{k,x}=\{v_{k,x},\mathcal T_z v_{k,x}\}$ through the cell $v_{k,x}$
with relabelled row and column
\[
  (h,i)=(-b,x-b)+\tau(h_*,i_*),\qquad
  (c,j)=(k,3x)+\tau(h_*,2-i_*).
\]
Since $c-h=k+b$, \eqref{cy:eq:plex} gives the parameters and symbol
\[
  e=b,\qquad d=2x+2\tau(1-i_*),\qquad
  (\sigma_1,u)=\bigl(\varepsilon^i(k-b+2\tau h_*),4q+2\tau-b\bigr).
\]
For each $k$, $x\mapsto d$ is a bijection $\Z_M\to2\Z_m$, so each
part has one marked rung.

To see that the symbols are distinct, recover $b,\tau,q$ in order from $u$.
Since $m=4m_0$, the formula for $u$ gives
\[
  b\equiv u\pmod2,\qquad \tau\equiv(u+b)/2\pmod2,\qquad
  q\equiv(u+b-2\tau)/4\pmod{m_0}.
\]
Thus $x,i$ are known ($q=0$ if $m_0=1$), and
$k=\varepsilon^i\sigma_1+b-2\tau h_*$ determines the rung.

It remains to locate repeated rows and columns. Using the representative
$h\in\{-1,0,1\}$, index the row and column pairs by
\[
  \begin{aligned}
    \rho_{k,x}&=(h,(i-h)\bmod M)=(-b+\tau h_*,x+\tau(i_*-h_*)),\\
    \kappa_{k,x}&=(c,j\bmod M)=(k+\tau h_*,3x+\tau(2-i_*)).
  \end{aligned}
\]
Both indices belong to $\Z_3\times\Z_M$. For fixed $k$ both second
coordinates permute $\Z_M$ since $3$ is a unit modulo $M$.

The only repeated row pairs are $\rho_{0,x}=\rho_{1,x}=(-b,x)$.
Indeed, in (i) $\rho_{2,x}=(1-b,x)\ne(-b,x)$.
In (ii) $\rho_{2,x}=(-b,x+m_0)$, whereas the first coordinate at
$x+m_0$ for $k=0,1$ is $-(1-b)$.

In (ii) the first coordinate of $\kappa_{k,x}$ is $k$, so $m_C(E)=1$.
In (i) the only repeated column pairs are given by
\[
  \kappa_{2,y}=\kappa_{0,x}
  \iff 3y+1=3x
  \iff y=x-3^{-1}\qquad\text{in }\Z_M.
\]

Each repetition gives a perfect matching between two rungs. Distinct
rungs have distinct symbols, so there are no other edges between them.
Contracting the rungs and suppressing parallel edges gives, for $x\in\Z_M$,
\[
  \begin{array}{ll}
    \textup{(i)}&
    E_{1,x}\xleftrightarrow{\mathrm{row}}E_{0,x}
           \xleftrightarrow{\mathrm{col}}E_{2,x-3^{-1}},\\
    \textup{(ii)}&
    E_{1,x}\xleftrightarrow{\mathrm{row}}E_{0,x}\qquad E_{2,x}\ \text{isolated}.
  \end{array}
\]
Each resulting path $P_j$ lifts to $P_j\cartprod K_2$. Indeed, label
the ends of the first rung $0,1$ and carry the labels along the
matchings. The end labelled $\epsilon$ on rung $r$ corresponds to
$(r,\epsilon)$, $1\le r\le j$, $\epsilon\in\{0,1\}$. In (i) we have $j=3$.
In (ii) $j=2,1$ give $\mathcal C_4,K_2$, respectively.
The colouring $(r,\epsilon)\mapsto r+\epsilon\bmod2$ uses each colour
once per rung, giving the two partial transversals.
\end{proof}

\begin{proof}[Proof of \cref{cy:thm:base}]
Put $t=|H|=3^\nu$. If $t\ge9$, use \cref{cy:lem:f} to choose
$f,f-I\in\operatorname{Sym}(\Z_t)$ with $b_f=2$. Take $K=H$,
$Q=G/H\cong C_m$ and $\theta=\varepsilon^{m/2}I$. The selection
in~\eqref{oddker:eq:cyclic-data} and the marking of \cref{liftall:lem:base}
give
\[
   m_R(E_K)=m_S(E_K)=m_C(E_Q)=1,\qquad
   m_C(E_K)=2,\quad m_R(E_Q)\le2.
\]
Indeed, three endpoints in one row would give a triangle in the bipartite
graph $\Gamma(E_Q)$. Both product bounds hold, so
\cref{oddker:lem:lift}\textup{(b)} gives $\mathcal P(G,z)$.

Let $t=3$. For $m\ge4$, \cref{cy:lem:plex,cy:lem:selected-pairs}
give the two conditions of \cref{liftall:def}. For $m=2$, inversion
would give $G\cong S_3$, so $\varepsilon=1$ and $G\cong C_6$.
Now \cref{liftall:lem:base} applies.
\end{proof}

\section{Local constructions and lifting data}
\label{local:sec}

In \cref{cy:sec} we allowed a column to occur twice among the
selected cells of $L_H$. To apply \cref{oddker:lem:lift}\textup{(a)}
in \cref{gns:sec} we need the selected cells to form a transversal.
The odd cycle of the return permutation in~\eqref{affine:eq:F} is
obtained by choosing a generator of $H^\theta$. To deal with the
case in which $H^\theta$ is noncyclic we prescribe the return
permutation $F$ itself. Since $F=f_0^{-1}\theta f_1$ and
$\theta^2=\id_H$, it follows that $f_1=\theta f_0F$.
We first use the Baer correspondence to give a criterion for this
construction to yield lifting data in groups of class at most two.

Let $H$ have odd order and nilpotency class at most two. The Baer
correspondence~\cite{Baer,Mihailovs2000} gives a Lie ring $L=\log H$
on the set $H$. Write $*$ for the group law, $w^{1/2}$ for the unique
square root of $w\in H$ and $[x,y]=x^{-1}*y^{-1}*x*y$ for the bracket.
Then
\[
  x+y=x*y*[x,y]^{-1/2},\qquad
  x*y=x+y+\tfrac12[x,y],\qquad x^n=nx\quad(n\in\Z).
\]
The bracket is biadditive and generates an additive subgroup
$[L,L]\le Z(L)$, where $Z(L)=\{x:[x,y]=0\text{ for all }y\in L\}$.
Moreover, $Z(L)=Z(H)$ and $\operatorname{Aut}(L)=\operatorname{Aut}(H)$.

For $g\in L$ put $f_{0,g}(x)=x-g$. The selected row $\gamma_g$ and
column $c_g=f_{0,g}(\gamma_g)$ satisfy $\gamma_g-c_g=g$. Prescribing
their sum by a map $\phi\colon L\to L$ gives
\[
  \gamma_g=\tfrac12(\phi(g)+g),\qquad c_g=\tfrac12(\phi(g)-g).
\]
The multiplicities of row $r$ and column $c$ are the fibre sizes of
$\phi+I$ at $2r$ and $\phi-I$ at $2c$, respectively. By biadditivity,
\[
  [\gamma_g,c_g]=\tfrac12[g,\phi(g)],\qquad
  \gamma_g*c_g=\phi(g)+\tfrac14[g,\phi(g)],
\]
where $x/4=(x/2)/2$.

For $\theta\in\operatorname{Aut}(H)$ with $\theta^2=I$, put
\[
  L_\pm=\{x\in L:\theta(x)=\pm x\},\qquad
  \pi_\pm(x)=\tfrac12(x\pm\theta(x)),\qquad Z_\pm=Z(L)\cap L_\pm.
\]
We have $\pi_\pm(x)\in L_\pm$ and $x=\pi_+(x)+\pi_-(x)$.
The intersection $L_+\cap L_-$ is trivial since $2x=0$ implies $x=0$.
Both projections preserve the centre, so additively
\[
  L=L_+\oplus L_-,\qquad Z(L)=Z_+\oplus Z_-.
\]

The unique odd cycle of $F_g$ will be obtained by translating a single
cycle $q$ on $L_+$ to the coset $L_++\pi_-(\gamma_g)$. We choose
$q$ to permute the cosets of $Z_+$ in $L_+$, a condition used to
show that $[x,f_{1,g}(x)]$ is constant on each coset of $Z(L)$.
The proof that $f_{1,g}$ is a complete mapping also uses the
bijectivity of $I+q$ to deduce that of $I+f_{1,g}$. To construct
such a cycle we adapt the harmonious ordering in~\cite{Harmonious}.

\begin{lemma}\label{e3:lem:cycle}
Let $A_*\le A_0$, where $A_0$ is abelian of odd order. There is a
single cycle $q$ on $A_0$ which permutes the $A_*$-cosets and for which
$I+q\in\operatorname{Sym}(A_0)$.
\end{lemma}

\begin{proof}
Induct on $|A_0|$, taking $q=I$ for $A_0=\{0\}$. Otherwise choose a
maximal subgroup $B<A_0$, taking $B\ge A_*$ if $A_*<A_0$.
Apply induction to $A_*\cap B\le B$ to obtain $q_B$.

The index $p=[A_0:B]$ is an odd prime. Fix $b\in A_0\setminus B$.
In the unique coordinates $ib+x$ with $0\le i<p$ and $x\in B$, put
\[
  q(ib+x)=
  \begin{cases}
    (i+1)b+x,&i<p-1,\\
    q_B(x),&i=p-1.
  \end{cases}
\]
This cycles the $B$-cosets and $q^p(ib+x)=ib+q_B(x)$, so $q$ is a
single cycle. It permutes the $A_*$-cosets by translation and induction
if $A_*\le B$, and trivially if $A_*=A_0$. Finally,
\[
  (I+q)(ib+x)=
  \begin{cases}
    (2i+1)b+2x,&i<p-1,\\
    (p-1)b+(I+q_B)(x),&i=p-1.
  \end{cases}
\]
The coset index $2i+1\bmod p$ determines $i$. The sum then determines
$x$ since $2I_B$ and $I_B+q_B$ are bijective.
\end{proof}

The first two conditions below control the selected rows, columns
and symbols. The third ensures that for each $x$ the values $f_{1,g}(x)$
run through $L$ as $g$ varies, just as $f_{0,g}(x)=x-g$ does.

\goodbreak
\begin{proposition}\label{e3:prop:criterion}
Let $H$ have odd order and nilpotency class at most two, and let
$\theta\in\operatorname{Aut}(H)$ satisfy $\theta^2=\id_H$.
Put $G=H\rtimes_\theta\langle t\rangle$ with $|t|=2$ and decompose
$L=\log H=L_+\oplus L_-$ additively as above.
Let $\beta\in\operatorname{Aut}(L_-,+)$ have odd order and satisfy
$\beta(Z_-)=Z_-$. Suppose that $\phi\colon L\to L$ satisfies the following conditions.
\begin{enumerate}[label=\textup{(\roman*)}]
\item For each $y\in L$ and $\epsilon\in\{1,-1\}$, the equation
$\phi(g)+\epsilon g=y$ has at most two solutions $g\in L$.
\item $\Psi\in\operatorname{Sym}(L)$, where
\begin{equation}\label{e3:eq:phi-criterion}
  \Psi(g)=\phi(g)+\tfrac14[g,\phi(g)]\qquad(g\in L).
\end{equation}
\item $\Delta_d\in\operatorname{Sym}(L_-)$ for every $d\in L_+$, where
\begin{equation}\label{e3:eq:general-fibre}
  \Delta_d(a)=\tfrac12\bigl((\beta-I)a+(\beta+I)\pi_-\phi(d+a)\bigr)
  \qquad(a\in L_-).
\end{equation}
\end{enumerate}
Then $\mathcal P(G,t)$ holds. If $\phi+I$ is bijective, the construction
gives distinct marked rows. If both $\phi\pm I$ are bijective, it gives
lifting data for $(H,\theta)$.
\end{proposition}

\begin{proof}
Choose $q$ by \cref{e3:lem:cycle} for $Z_+\le L_+$. For $g\in L$
put $w_g=\pi_-(\gamma_g)$ and define
\[
  F_g(h+w_g+u)=q(h)+w_g-\beta u\qquad(h\in L_+,\ u\in L_-).
\]
This permutation has a single cycle on $L_++w_g$, of odd length
and containing $\gamma_g$. Any point of odd period $j$ satisfies
\[
   (-\beta)^ju=u
   \quad\Longrightarrow\quad
   u=(-\beta)^{j|\beta|}u=-u
   \quad\Longrightarrow\quad u=0,
\]
since $\beta$ and $L_-$ have odd order. Thus the odd cycle is unique.
The same argument with $j=1$ gives $\ker(I+\beta)=\{0\}$, so $I+\beta$
is bijective.

Set $f_{0,g}(x)=x-g$ and $f_{1,g}=\theta f_{0,g}F_g$, so that
$f_{0,g}(\gamma_g)=c_g$ and $f_{0,g}^{-1}\theta f_{1,g}=F_g$.
Write $x=h+w$, $g=d+a$ with $h,d\in L_+$ and $w,a\in L_-$.
Substituting $u=w-w_g$ and $2w_g=\pi_-\phi(d+a)+a$ gives
\[
 \begin{aligned}
 f_{1,g}(h+w)
    &=\theta\bigl(q(h)+w_g-\beta(w-w_g)-d-a\bigr)\\
    &=q(h)+\beta w-\delta_g,\\
 \delta_g&=d+(I+\beta)w_g-a=d+\Delta_d(a).
 \end{aligned}
\]
Since $\Delta_d\in\operatorname{Sym}(L_-)$ for every $d\in L_+$,
$(d,a)\mapsto(d,\Delta_d(a))$ permutes $L_+\oplus L_-$.
Hence $g\mapsto\delta_g$ permutes $L$. Fix $h\in L_+$ and $w\in L_-$.
As $g$ runs through $L$, the values $f_{0,g}(h+w)=h+w-g$ and
$f_{1,g}(h+w)=q(h)+\beta w-\delta_g$ each run through $L$ once.

To check completeness, fix $g$. Both $f_{0,g}$ and $f_{1,g}$ permute $L$,
as do the sums
\[
  (I+f_{0,g})(x)=2x-g,\qquad
  (I+f_{1,g})(x)=(I+q)(h)+(I+\beta)w-\delta_g,
\]
since $2I$, $I+q$ and $I+\beta$ are bijective on their respective groups.
Take $\alpha=f_{e,g}$ for $e\in\{0,1\}$. Translation, the coset property of
$q$ and $\beta(Z_-)=Z_-$ ensure that $\alpha$ permutes the $Z(L)$-cosets.
On $D=b+Z(L)$ we therefore have
\[
  (I+\alpha)(D)=b+\alpha(b)+Z(L),\qquad
  x*\alpha(x)=(I+\alpha)(x)+\tfrac12[b,\alpha(b)]\quad(x\in D).
\]
The first equality follows from inclusion and injectivity, the second
from centrality of $x-b$ and $\alpha(x)-\alpha(b)$. The bracket term
is central, so the product map sends $D$ bijectively onto the same coset
as $I+\alpha$. These images partition $L$, proving completeness.

This verifies \cref{oddker:def:data}\textup{(i)--(iii)} for $K=H$.
For $E_H=\{(\gamma_g,c_g;\Psi(g)):g\in L\}$, the bounds on the fibres
of $\phi\pm I$ and the bijectivity of $\Psi$ give
\[
 \begin{aligned}
   m_R(E_H)&=\max_{y\in L}|\{g\in L:\phi(g)+g=y\}|\le2,\\
   m_C(E_H)&=\max_{y\in L}|\{g\in L:\phi(g)-g=y\}|\le2,\qquad m_S(E_H)=1.
 \end{aligned}
\]
In $Q=G/H\cong C_2$ mark the rung through $(1_Q,1_Q;1_Q)$, starting
at this cell. Its endpoints occupy distinct rows and columns and induce
one edge, so \cref{oddker:lem:lift}\textup{(b)} gives $\mathcal P(G,t)$.

By \eqref{oddker:eq:selected} and its $\mathcal T_t$-image, the marked
rows are $\gamma_g$ and $\gamma_g t$. They exhaust $H$ and $Ht$,
respectively, if $\phi+I$ is bijective. If $\phi-I$ is also bijective,
$E_H$ is a transversal, giving \cref{oddker:def:data}\textup{(iv)}.
\end{proof}

For $\beta=I$, \eqref{e3:eq:general-fibre} becomes
\begin{equation}\label{e3:eq:fibre}
  \Delta_d(a)=\pi_-\phi(d+a)\qquad(d\in L_+,\ a\in L_-).
\end{equation}
Thus \cref{e3:prop:criterion}\textup{(iii)} requires $\pi_-\phi(d+a)$
to determine $a$ for each fixed $d\in L_+$.

For cyclic $H$, identify $L$ with $\Z_{|H|}$. The index $j$ in
\eqref{oddker:eq:cyclic-data} is column minus row, so $g=-j$.
With $f(j)=\phi(-j)$ we have, independently of $\theta$,
\[
   (\gamma_{-j},c_{-j})=\tfrac12(f(j)-j,f(j)+j),\qquad
   (f\pm I)(j)=(\phi\mp I)(-j).
\]
Since $\Psi=\phi$, \cref{e3:prop:criterion}\textup{(ii)} gives
$f\in\operatorname{Sym}(L)$. If $\phi+I$ is bijective, so is $f-I$,
and the bound on the fibres of $\phi-I$ gives $b_f\le2$.

For $\beta=I$ and $\theta=\pm I$, the bijectivity of $\phi$ implies
that of every $\Delta_d$. If $\theta=I$,
then $L_-=\{0\}$ and $\delta_{-j}=-j$. If $\theta=-I$, then
$L_+=\{0\}$, $\Delta_0=\phi$ and $\delta_{-j}=f(j)$.
When $\phi+I$ is bijective we thus recover \eqref{oddker:eq:cyclic-data}.
Indeed, $s_j=(1+\theta(1))/2$ generates $L_+$ independently of $j$.
Taking $q(h)=h+s_j$ gives $(I+q)(h)=2h+s_j$ and the right translations
in~\eqref{affine:eq:F},
\[
  f_{0,-j}(y)=y+j,\qquad f_{1,-j}(y)=y+s_j-\delta_{-j}=y+B_j.
\]

\goodbreak
\begin{corollary}\label{e3:cor:prime-to-three}
If $K$ has nilpotency class at most two, $\gcd(|K|,6)=1$ and
$\theta\in\operatorname{Aut}(K)$ satisfies $\theta^2=\id_K$, then
$(K,\theta)$ has lifting data.
\end{corollary}

\begin{proof}
On $L=\log K$ take $\phi=3I$ and $\beta=I$. Since $[g,3g]=0$,
\eqref{e3:eq:phi-criterion} and \eqref{e3:eq:fibre} give
\[
  \phi+I=4I,\qquad \phi-I=2I,\qquad \Psi=3I,\qquad \Delta_d=3I_{L_-}.
\]
All four maps are bijective since $\gcd(|K|,6)=1$, so
\cref{e3:prop:criterion} applies.
\end{proof}

We now consider groups of exponent three. For subgroups $A,B$ of
a group we write $[A,B]=\langle[x,y]:x\in A,\ y\in B\rangle$.
Write $\exp H=\operatorname{lcm}\{|x|:x\in H\}$ and let $C_p^s$ denote
the direct product of $s$ copies of $C_p$. For $H\cong C_3^d$, $d\ge1$,
the map $\phi=3I$ used to prove \cref{e3:cor:prime-to-three} vanishes, so $\Psi=0$.
In fact no scalar $a\in\F_3$ makes $a,a+1,a-1$ all nonzero.

For $d\ge2$ take $\beta=I$ and let $M$ represent a linear map $\phi$
in a $\theta$-eigenbasis. Then $\Psi=\phi$, and by \eqref{e3:eq:fibre}
the linear part of $\Delta_u$ for $u\in L_+$ is the principal submatrix
on the $(-1)$-eigenvectors. To handle all $\theta$ it suffices that
every principal minor of $M$ be nonzero and $\det(M+I)\det(M-I)\ne0$.

For $J,K\subseteq D=\{1,\ldots,d\}$, $v\in\F_3^d$ and $M\in\F_3^{d\times d}$, write
\[
  J^c=D\setminus J,\qquad v_J=(v_i)_{i\in J},\qquad
  M_{J,K}=(M_{ij})_{i\in J,\,j\in K}.
\]

\begin{lemma}\label{e3:lem:matrices}
Let $e_1,\ldots,e_d$ be the standard basis of $\F_3^d$, where $d\ge2$,
and put $e_{d+1}=e_1$. Define $\Pi_d e_i=e_{i+1}$ and
$\mathsf M_d=\operatorname{diag}(1,\ldots,1,-1)-\Pi_d$.
Then every principal submatrix of $\mathsf M_d$ is invertible, as are
$\mathsf M_d\pm I$.
\end{lemma}

\begin{proof}
Fix $J\subseteq D$ and $t\in\F_3$. In a nonzero term of
$\det((\mathsf M_d+tI)_{J,J})$, choosing the off-diagonal entry of
column $i$ occupies row $i+1$ modulo $d$. Thus $i+1\in J$, and column
$i+1$ must also use its off-diagonal entry. Iteration forces $J=D$
and the choice of all $d$ off-diagonal entries.

Each proper principal minor of $\mathsf M_d$ is therefore a product of
diagonal entries, equal to $\pm1$ (the empty product is $1$).
For $J=D$ the cycle contributes $(-1)^{d-1}(-1)^d=-1$, giving
\[
    \det(\mathsf M_d+tI)=(1+t)^{d-1}(-1+t)-1.
\]
This is $-2=1$ in $\F_3$ for $t=0$ and $-1$ for $t=\pm1$.
\end{proof}

In dimension one neither choice of $\theta$ on $C_3$ admits lifting
data. All six permutations of $\F_3$ have the form $x\mapsto ax+b$
with $a=\pm1$, $b\in\F_3$. Completeness forces $a+1\ne0$, hence $a=1$.
Thus the only transversals of $L_{C_3}$ are
\[
  T_b=\{(x,x+b;2x+b):x\in\F_3\},\qquad b\in\F_3.
\]
By \cref{oddker:def:data}\textup{(i)--(ii)} the graphs of the $f_{0,j}$
would be the three distinct $T_b$. Selecting one cell from each gives
$|E_{C_3}\cap T_b|=1$ for every $b$. This contradicts (iv), which
requires $E_{C_3}$ to be one of the $T_b$.

For the induction we need a $\theta$-invariant normal subgroup
isomorphic to $C_3^2$. The following lemma also gives the characteristic
subgroup used in \cref{gns:sec}. For a $p$-group $T$ put
\[
  Z_2(T)=\{x\in T:[x,y]\in Z(T)\text{ for all }y\in T\},\qquad
  \Omega_1(T)=\langle x\in T:x^p=1\rangle .
\]

\goodbreak
\begin{lemma}\label{gns:cor:involution}
Let $T$ be a $p$-group for an odd prime $p$, and let $\theta\in\operatorname{Aut}(T)$
satisfy $\theta^2=\id_T$. Assume that $E\trianglelefteq T$, $\theta(E)=E$,
$\exp E=p$ and $|E|\ge p^2$. Then $E$ contains a $\theta$-invariant
$K\cong C_p^2$ normal in $T$. If $T$ is noncyclic, one may take
$E=\Omega_1(Z_2(T))$, characteristic in $T$ and of class at most two.
\end{lemma}

\begin{proof}
We construct $1=E_0<E_1<E_2\le E$ with $E_i\trianglelefteq T$,
$\theta(E_i)=E_i$ and $|E_i|=p^i$. Given $E_i$ for $i=0,1$, let
$V_i=(E/E_i)\cap Z(T/E_i)$. This is the fixed subgroup for conjugation
by $T$ on $E/E_i$. All other orbits have size divisible by $p$, so
\[
     |V_i|\equiv [E:E_i]\equiv0\pmod p.
\]
Thus $V_i$ is nontrivial. Being central of exponent $p$, it is an
$\F_p$-vector space. The automorphism induced by $\theta$ preserves
$V_i$ and squares to $I$. Since $p$ is odd, $X^2-1$ splits into
distinct linear factors, giving an invariant line $W_i\le V_i$.
Its preimage $E_{i+1}=\{x\in E:xE_i\in W_i\}$ satisfies
\[
 [E_{i+1}:E_i]=p,\qquad [T,E_{i+1}]\le E_i,\qquad
 \theta(E_{i+1})=E_{i+1}.
\]
Taking $i=0,1$ in turn, we obtain a $\theta$-invariant subgroup
$K=E_2$ normal in $T$. Since $K$ has order $p^2$, it is abelian,
and its exponent is $p$ because $K\le E$. Hence $K\cong C_p^2$.

For noncyclic $T$, both $U=Z_2(T)$ and $E=\Omega_1(U)$ are characteristic
in $T$. By Bender and Glauberman~\cite{BenderGlauberman}, $E$ is
noncyclic, so $|E|\ge p^2$. Since $[U,U]\le Z(T)\cap U\le Z(U)$,
$U$ has class at most two. For $x,y\in U$ with $x^p=y^p=1$,
\[
 [y,x]^p=[y,x^p]=1,\qquad
 (xy)^p=x^py^p[y,x]^{p(p-1)/2}=1
\]
as $p$ is odd. The elements of order dividing $p$ thus form a subgroup,
necessarily $E$, proving $\exp E=p$.
\end{proof}

Normal subgroups isomorphic to $C_3^2$ have been used to construct
strong complete mappings~\cite{AkhtarGagola} and colouring
bijections~\cite{Grzeszczuk}. For such a subgroup $K\trianglelefteq H$,
\cref{oddker:lem:composition} requires $\theta(K)=K$ and lifting data on
both $K$ and $H/K$. When $|H|=27$ the quotient is $C_3$, so we must
treat this case directly.

\goodbreak
\begin{theorem}\label{e3:thm:exponentthree}
Let $\exp H=3$, $|H|\ge9$ and $\theta\in\operatorname{Aut}(H)$ with $\theta^2=\id_H$.
Then $(H,\theta)$ has lifting data. In particular,
$\mathcal P(H\rtimes_\theta C_2,t)$ holds for the generator $t$ of $C_2$.
\end{theorem}

\begin{proof}
By Cauchy's theorem $H$ is a $3$-group. We construct lifting data
by induction on $|H|$.

Suppose first that $H$ is abelian, as it is for $|H|=9$.
Choose bases of $L_+$ and $L_-$ to identify $L=H$ with $\F_3^d$,
$d\ge2$, and let $\mathcal I\subseteq D$ index the basis vectors in $L_-$.
Take $\beta=I$ and let $\phi$ have matrix $\mathsf M_d$ in this basis.
For fixed $u\in L_+$, \eqref{e3:eq:fibre} gives
\[
  (\Delta_u(a))_{\mathcal I}
    =(\mathsf M_d)_{\mathcal I,\mathcal I}a_{\mathcal I}
     +(\mathsf M_d)_{\mathcal I,\mathcal I^c}u_{\mathcal I^c}
     \qquad(a\in L_-).
\]
By \cref{e3:lem:matrices} the linear part is invertible, as are
$\Psi=\phi$ and $\phi\pm I$. Hence \cref{e3:prop:criterion} gives lifting data.

If $H$ is nonabelian and $|H|\ge81$, apply \cref{gns:cor:involution}
with $T=E=H$ to obtain a $\theta$-invariant normal subgroup $K\cong C_3^2$.
The restriction $\theta|_K$ and the induced automorphism $\quottheta$
of $H/K$ both square to the identity. Since
\[
  \exp K=\exp(H/K)=3,\qquad 9=|K|\le |H/K|=|H|/9<|H|,
\]
induction gives lifting data for $(K,\theta|_K)$ and $(H/K,\quottheta)$.
They combine by \cref{oddker:lem:composition}.

It remains to construct lifting data for nonabelian $H$ of order $27$.
Since $Z(H)\ne1$ and $H/Z(H)$ is noncyclic, $|Z(H)|=3$ and
$H/Z(H)\cong C_3^2$. Thus $H$ has class two and $L=\log H$ is a
three-dimensional Lie algebra over $\F_3$.

Extend bases of $Z_\pm$ to bases of $L_\pm$. The two new eigenvectors
$e_1,e_2$ span $L$ modulo the centre. Write $\theta e_i=\lambda_i e_i$
with $\lambda_i=\pm1$, ordering them so that
$(\lambda_1,\lambda_2)\ne(-1,1)$. Their bracket is nonzero, since
otherwise $[L,L]=0$. Hence
\[
  e_3=[e_1,e_2],\qquad Z(L)=\F_3e_3,\qquad
  \theta e_3=\lambda_1\lambda_2e_3.
\]

A linear $\phi$ preserving $Z(L)$ cannot give all three bijections
$\Psi,\phi\pm I$. On this line $\Psi=\phi$, so injectivity of $\Psi$
would force $\phi$ to act by $\pm1$,
making one of $\phi\pm I$ singular. Write $g=(x,y,c)$ in the basis
above and seek $\phi(g)=(y,v,c')$ with $v$ depending on $c$.
Since $4=1$ in $\F_3$, \eqref{e3:eq:phi-criterion} gives
\[
  \Psi(g)=\phi(g)+[g,\phi(g)]=(y,v,c'+xv-y^2).
\]
To cancel $xv$ and retain $x$ with coefficient one, put
$k(u)=-1-u^2$ for $u\in\F_3$ and set
\begin{equation}\label{e3:eq:heisenberg}
  \phi(x,y,c)=(y,v,c'),\quad
  v=k(y)\bigl(c+(y+1)x\bigr),\quad c'=(1-v)x-k(v)y-v.
\end{equation}
Since $k(u)^2=1$ throughout $\F_3$,
\[
   c=k(y)v-(y+1)x,\qquad
   \Psi(x,y,c)=\bigl(y,v,x-k(v)y-v-y^2\bigr).
\]
Thus $\Psi$ determines $y,v$, then $x$ and finally $c$, proving bijectivity.

To invert $\phi+\epsilon I$ for $\epsilon=\pm1$, write
\[
   (s_1,s_2,s_3)=(y+\epsilon x,v+\epsilon y,c'+\epsilon c).
\]
We have $x=\epsilon(s_1-y)$ and $v=s_2-\epsilon y$. To recover $y$,
use $y^3=y$ and $s_2=v+\epsilon y$ to obtain
\[
   -k(v)y+\epsilon k(y)v
   =(1+v^2)y-\epsilon(1+y^2)v=s_2^2y-\epsilon v.
\]
Substitution in $s_3$ gives
\[
  \begin{aligned}
    s_3&=(1-\epsilon-s_2)x-(1+\epsilon)v+s_2^2y\\
       &=\epsilon(1-\epsilon-s_2)s_1-(1+\epsilon)s_2-k(s_2-\epsilon)y.
  \end{aligned}
\]
As $k(s_2-\epsilon)^2=1$, this yields
\[
  y=k(s_2-\epsilon)\bigl(\epsilon(1-\epsilon-s_2)s_1-(1+\epsilon)s_2-s_3\bigr).
\]
Hence $x,v$ and $c=k(y)v-(y+1)x$ are determined for either sign.

It remains to choose $\beta$ so that every $\Delta_d$ in
\eqref{e3:eq:general-fibre} is bijective. Identify $L_\pm$ with the
coordinate spaces given by $(\lambda_1,\lambda_2,\lambda_1\lambda_2)$.

For $(+,+,+)$ and $(+,-,-)$ take $\beta=I$. In the first case
$L_-=\{0\}$. In the second, for fixed $x$, \eqref{e3:eq:fibre} and
\eqref{e3:eq:heisenberg} give $\Delta_x(y,c)=(v,c')$ with inverse
\[
  y=k(v)\bigl((1-v)x-v-c'\bigr),\qquad c=k(y)v-(y+1)x.
\]

For $(-,-,+)$ fix $c$. Here $\beta=I$ gives $\Delta_c(x,y)=(y,v)$,
which does not determine $x$ when $y=-1$. Take the shear $\beta(x,y)=(x,x+y)$ on
$L_-=\F_3^2$, of order three and preserving $Z_-=\{0\}$.
Since $k(y)(y+1)+1/2=k(y+1)$ in $\F_3$, \eqref{e3:eq:general-fibre} gives
\[
  \begin{aligned}
    \Delta_c(x,y)&=\bigl(y,v+(x+y)/2\bigr)
                  =\bigl(y,k(y)c+y/2+k(y+1)x\bigr),\\
    \Delta_c^{-1}(y,w)&=\bigl(k(y+1)(w-k(y)c-y/2),y\bigr).
  \end{aligned}
\]
Thus \cref{e3:prop:criterion} applies for all three sign patterns,
completing the induction. In every case \cref{oddker:lem:lift}\textup{(a)}
with $K=H$ and $Q=C_2$ gives $\mathcal P(H\rtimes_\theta C_2,t)$.
\end{proof}

The final case of the induction in \cref{gns:sec} has
$G=H\rtimes_\theta\langle t\rangle$,
$|t|=2$, $|H|=27$ and $\exp H\in\{3,9\}$. By \cref{e3:thm:exponentthree}
only exponent nine remains. Here we need $\mathcal P(G,t)$ alone, so
the bounds in \cref{oddker:lem:lift}\textup{(b)} suffice.

\goodbreak
\begin{lemma}\label{e3:lem:order27}
Let $|H|=27$, $\exp H=9$ and $\theta\in\operatorname{Aut}(H)$ with $\theta^2=\id_H$.
Then $\mathcal P(H\rtimes_\theta C_2,t)$ holds for the generator $t$ of $C_2$.
\end{lemma}

\begin{proof}
Put $G=H\rtimes_\theta C_2$. Since $Z(H)\ne1$, the order of $H/Z(H)$
divides nine, so the quotient is abelian and $H$ has class at most two.
For $L=\log H$ the identity $x^n=nx$ gives $\exp(L,+)=9$, whence
$(L,+)\cong C_9\oplus C_3$. Decompose $L_+$ and $L_-$ separately
into cyclic groups. Uniqueness of the elementary divisors gives
\[
  L=\langle u_9\rangle\oplus\langle u_3\rangle,\qquad
  |u_i|=i,\qquad \theta u_i=\varepsilon_i u_i\quad(i=9,3,\ \varepsilon_i=\pm1).
\]

Suppose first that $H$ is nonabelian. We lift from a cyclic quotient
of order six. Since $H/Z(H)$ is noncyclic, $|Z(H)|=3$.
Now $[3u_9,u_9]=0$ and $[3u_9,u_3]=[u_9,3u_3]=0$, so
$3L=\langle3u_9\rangle\le Z(L)$, with equality since both have order three.
As $L$ has class two, $0\ne[u_9,u_3]\in Z(L)=3L$. Thus $\theta|_{3L}=\varepsilon_9 I$ gives
\[
  \varepsilon_9[u_9,u_3]=\theta[u_9,u_3]
                       =\varepsilon_9\varepsilon_3[u_9,u_3].
\]
The bracket has order three, forcing $\varepsilon_3=1$.

By $u_9^n=nu_9$, the summand $K=\langle u_9\rangle$ is also cyclic
of order nine in $H$. Since $[H,H]\le3L\le K$ and $\theta(K)=K$,
we have $K\trianglelefteq G$. The generator $u_3K$ of $H/K$ is fixed
by $\theta$, so $Q=G/K\cong C_3\times C_2\cong C_6$.

By \cref{liftall:lem:base}, $\mathcal P(Q,tK)$ holds with distinct
marked columns. Three marked cells in one row would form a triangle
in the bipartite graph $\Gamma(E_Q)$. On $K\cong\Z_9$ we have
$\theta|_K=\varepsilon_9 I$. Choose $f,f-I\in\operatorname{Sym}(\Z_9)$
with $b_f=2$ by \cref{cy:lem:f}. By the calculation
following~\eqref{oddker:eq:cyclic-data},
the shifts in~\eqref{affine:eq:F} with the selection
in~\eqref{oddker:eq:cyclic-data} satisfy
\cref{oddker:def:data}\textup{(i)--(iii)}, and
\[
  m_R(E_Q)\le2,\qquad m_C(E_Q)=1,\qquad
  m_R(E_K)=m_S(E_K)=1,\qquad m_C(E_K)=2.
\]
Both products in \cref{oddker:lem:lift}\textup{(b)} are at most two,
giving $\mathcal P(G,t)$.

Suppose now that $H$ is abelian. We use \cref{e3:prop:criterion}
with $\beta=I$ for all signs, including $\varepsilon_3=-1$.
To apply $\mathsf M_3$, write the $C_9$ coordinate in base three.
With digits $b,x,c\in\{0,1,2\}$ representing elements of $\F_3$,
define a bijection
\[
  v\colon L\longrightarrow\F_3^3,\qquad
  g=(x+3c)u_9+bu_3\longmapsto (b,x,c)^{\mathsf T}.
\]
Put $\phi(g)=(x'+3c')u_9+b'u_3$, with digits given over $\F_3$ by
\[
  v(\phi(g))=\begin{pmatrix}b'\\x'\\c'\end{pmatrix}
  =\mathsf M_3\begin{pmatrix}b\\x\\c\end{pmatrix},\qquad
  \mathsf M_3=\begin{pmatrix}1&0&2\\2&1&0\\0&2&2\end{pmatrix}.
\]
The bracket vanishes, so $\Psi=\phi=v^{-1}\mathsf M_3v$ is bijective
by \cref{e3:lem:matrices}.

For $\epsilon=\pm1$ the integer sum $x'+\epsilon x$ gives a carry
$\kappa=\lfloor(x'+\epsilon x)/3\rfloor\in\{0,\epsilon\}$. Thus
\[
  v((\phi+\epsilon I)(g))
  =(\mathsf M_3+\epsilon I)v(g)+(0,0,\kappa)^{\mathsf T}
  \qquad\text{in }\F_3^3.
\]
Since $\mathsf M_3+\epsilon I$ is invertible by \cref{e3:lem:matrices},
each fibre of $\phi+\epsilon I$ contains at most one element per carry,
hence at most two, proving \cref{e3:prop:criterion}\textup{(i)}.

To verify \cref{e3:prop:criterion}\textup{(iii)}, let $\mathcal I$ index the negative signs in
$(\varepsilon_3,\varepsilon_9,\varepsilon_9)$. The projection $\pi_-$
retains precisely these digits, keeping or discarding $x,c$ together.
For $d\in L_+$ and $a\in L_-$ at most one summand has a nonzero $C_9$
coordinate, so $v(d+a)=v(d)+v(a)$. By \eqref{e3:eq:fibre},
\[
  v(\Delta_d(a))_{\mathcal I}
    =(\mathsf M_3)_{\mathcal I,\mathcal I}v(a)_{\mathcal I}
     +(\mathsf M_3)_{\mathcal I,\mathcal I^c}v(d)_{\mathcal I^c}.
\]
In the coordinates $a\mapsto v(a)_{\mathcal I}$ identifying $L_-$ with
$\F_3^{\mathcal I}$ as sets, $\Delta_d$ is affine with invertible linear
part by \cref{e3:lem:matrices}. Thus each $\Delta_d$ is bijective, and
\cref{e3:prop:criterion} gives $\mathcal P(G,t)$.
\end{proof}

\section{Extensions of \texorpdfstring{$S_3$}{S3}}\label{affine:sec:uniform}

To apply \cref{oddker:lem:lift} we need a partition of the quotient
table into $2$-plexes with marked pairs.
In \cref{prelim:lem:six} we dealt with $S_3$ using a direct colouring.
This colouring does not give the required partition of $L_{S_3}$.
In this section we deal with the case in which $G/K\cong S_3$ and
$K$ is a nontrivial elementary abelian $p$-group for some prime $p\ge5$.
In order to prove \cref{affred:lem:over-s3} we first consider the
irreducible $S_3$-modules and then apply \cref{e3:cor:prime-to-three}
to a maximal proper submodule of $K$ in the reducible case.

Let $\pi\colon G\twoheadrightarrow S_3$ have kernel $K\cong C_p^n$,
where $n\ge1$, and fix an involution $z\in G$.
We shall prove that $\mathcal P(G,z)$ holds with distinct marked
columns.

Put $H=\pi^{-1}(A_3)$, where $A_3$ is the alternating subgroup of $S_3$.
Then $|H|=3|K|$ is odd and $[G:H]=2$. Hence $\pi(z)$ is a transposition and
$G=H\rtimes\langle z\rangle$. Since $G/H\cong C_2$, either rung of the single
$2$-plex $L_{G/H}$ gives the required marking in the quotient.

Since $K$ is abelian, conjugation makes it an $\F_pS_3$-module via
$\pi(g)\cdot x=gxg^{-1}$ for $g\in G$, $x\in K$. For split extensions
with irreducible kernel we use the right translations
in~\eqref{affine:eq:F} to lift from $G/H$.

For an $\F_pS_3$-module $W$, write $s\in S_3$ also for its action and
$W^s=\{w\in W:sw=w\}$. The trivial and sign modules are $\F_p$ with
$sw=w$ and $sw=\operatorname{sgn}(s)w$, respectively. On the standard
module $V=\{(a,b,c)\in\F_p^3:a+b+c=0\}$, $S_3$ permutes coordinates.

\begin{lemma}\label{affred:lem:modules}
Let $p\ge5$ be prime. Up to isomorphism, the irreducible
$\F_pS_3$-modules are the trivial, sign and standard modules.
Given a three-cycle $r$ and a transposition $\tau\in S_3$, there is a basis of
$V$ in which the matrices of $r$ and $\tau$ are, respectively,
\begin{equation}\label{affred:eq:standard}
  R_V=\begin{pmatrix}0&-1\\1&-1\end{pmatrix},
  \qquad S_V=\begin{pmatrix}0&1\\1&0\end{pmatrix}.
\end{equation}
\end{lemma}

\begin{proof}
Since $p\ne2$, $\tau$ is diagonalisable. If $\tau$ acts as a scalar,
$\tau r\tau=r^{-1}$ and $r^3=I$ force $r=I$. Thus the only one-dimensional
actions of $S_3=\langle r,\tau\rangle$ are trivial and sign. Neither occurs
on a line in $V$, since $V^r=\{(a,a,a):3a=0\}=0$. Hence $V$ is
irreducible.

Let $W$ be irreducible. As $\langle r\rangle\trianglelefteq S_3$,
$W^r$ is a submodule. If $W^r=W$, any eigenline of $\tau$ is a submodule,
so $\dim W=1$. Otherwise $W^r=0$ and $\tau\ne-I$. Choose $0\ne v\in W^\tau$.
Then $\tau$ interchanges $rv,r^2v$ and $v+rv+r^2v\in W^r=0$, so
\[
  r(rv)=r^2v,\qquad r(r^2v)=-rv-r^2v.
\]
Thus $rv,r^2v$ span a nonzero submodule, hence all of $W$. They are
independent since $r$ acts trivially in dimension one. This gives
\eqref{affred:eq:standard} on $W$ and in particular on $V$, so
$W\cong V$.
\end{proof}

On the trivial and sign modules $A_3$ acts trivially, so its
preimage in either split extension is $C_p\times C_3\cong C_{3p}$.
We use the same cells for both actions of $z$.

\begin{lemma}\label{invbridge:lem:cpxs3}
Let $p\ge5$ be prime. If $G=C_p\times S_3$, take $z=(1_{C_p},\sigma)$
with $\sigma$ a transposition. If $G=D_{3p}=C_{3p}\rtimes_{-1} C_2$,
let $z$ generate the displayed complement. Then $\mathcal P(G,z)$
holds with distinct marked columns in both cases.
\end{lemma}

\begin{proof}
Write $G=H\rtimes_\theta\langle z\rangle$, with $H=C_p\times A_3$ or
$H=C_{3p}$, respectively. Identify $H$ with $\Z_{3p}$. In Chinese
remainder coordinates $(y_p,y_3)=(y\bmod p,y\bmod3)\in\F_p\oplus\F_3$,
the two actions are $\theta(a,b)=(a,-b)$ and $\theta=-I$, respectively.

Index the cells by $j\in J=H$ and use the proof of \cref{cy:lem:f}
with $t=3p$. Put $\mathcal I_0=\{0,\ldots,p-1\}$,
$\mathcal I_1=\mathcal I_0+(3p+1)/2$ and
\[
  \delta=\mathbf1_{\mathcal I_0}-\mathbf1_{\mathcal I_1},\qquad
  f(j)=-2j-\delta(j)\quad(j\in H).
\]
We read $\delta(j)$ modulo $3p$ in $H$ and modulo $p$ in $\F_p$.
Then $f$ and $f-I$ permute $H$, and $f+I$ takes each value at most
twice. We use the permutation $\tfrac12(f-I)$ for the column
coordinate, interchanging the formulas for $x_j$ and $c_j$
in~\eqref{oddker:eq:cyclic-data}. Thus
\[
  x_j=\tfrac12(f(j)+j),\quad c_j=\tfrac12(f(j)-j),\quad
  x_j+c_j=f(j),\quad A_j=c_j-x_j=-j.
\]
Each of $c_j$, $x_j+c_j$ and $A_j$ runs through $H$ once, and no row
occurs more than twice.

It remains to choose generators $s_j$ of $H^\theta$ for which the
$B_j$ are distinct. By~\eqref{affine:eq:F},
\[
  B_j=-x_j+s_j+\theta(c_j)=-f(j)+s_j+(I+\theta)c_j.
\]
For $D_{3p}$, $H^\theta=\{0\}$, so $s_j=0$ and $B_j=-f(j)$.
For $C_p\times S_3$, $\theta\notin\{I,-I\}$ and
$H^\theta=\F_p\oplus\{0\}$. Write $y=f(j)$ and $s_j=(q_j,0)$.
Then $B_j=(q_j-j_p,-y_3)$. Since $y_p=-2j_p-\delta(j)$, we obtain
\[
  B_j=(1+y_p/2,-y_3)\qquad\text{by taking}\qquad
  q_j=1-\delta(j)/2\in\{1/2,1,3/2\}\subseteq\F_p^\times.
\]
Thus $j\mapsto B_j$ is bijective. By~\eqref{lift:eq:translations},
$\mathcal P(G,z)$ holds with \mbox{$m_C(E_G)=m_C(E_H)=1$}.
\end{proof}

It remains to consider the standard module. In this case we use the
following affine construction.

\begin{theorem}\label{affine:thm:uniform}
Let $p\ge5$ be prime, and let $B_p=V\rtimes S_3$, where $V$ is the
standard module. For every transposition $z\in S_3\le B_p$,
$\mathcal P(B_p,z)$ holds with distinct marked columns. Each part of
the partition constructed below induces the disjoint union of one
$M_{2p}$ and $(3p-1)/2$ copies of $\mathcal C_{4p}\cartprod K_2$.
\end{theorem}

\begin{proof}
Fix a three-cycle $r$ and put $H=V\rtimes\langle r\rangle$, so
$B_p=H\rtimes_\theta\langle z\rangle$ with $\theta$ conjugation by $z$.
In the basis of~\eqref{affred:eq:standard} write $(v,i)=vr^i$ for
$v=(v_1,v_2)\in\F_p^2$, $i\in\F_3$. With vectors as columns,
\begin{equation}\label{affine:eq:law}
  (v,i)(v',i')=(v+R_V^iv',i+i'),\qquad \theta(v,i)=(S_Vv,-i).
\end{equation}
Hence $H^\theta=\{((a,a),0):a\in\F_p\}$ is cyclic of order $p$.

For each $j=(k,u,w)\in J=\F_3\times\F_p^2$ we seek a cell
$(x_j,c_j;x_jc_j)$ of $L_H$ and a generator $s_j$ of $H^\theta$.
Since $|J|=|H|$, the criterion in~\eqref{lift:eq:translations} reduces the task
to ensuring that each of
\[
  c_j,\qquad x_jc_j,\qquad A_j=x_j^{-1}c_j,\qquad B_j=x_j^{-1}s_j\theta(c_j)
\]
determines $j$ and no row $x_j$ occurs more than twice.

Prescribe $k$ as the exponent of $r$ in the symbol. Rows in $V$
can hold at most $2p^2$ of the $3p^2$ cells, so we use both $V$ and
$Vr^{-1}$. Take row and column exponents $-e$ and $k+e$, where
$e=\eta(w)$ for a map $\eta\colon\F_p\to\{0,1\}$. A column will
determine $w$ up to reflection $w\mapsto2-w$, whereas a row will
give three consecutive candidates.
We therefore choose $\eta$ invariant under reflection and nonconstant
on every three consecutive points.

On the cycle $\mathcal C_p$ with edges $\{w,w+1\}$, put
$\eta(w)=\operatorname{dist}_{\mathcal C_p}(w,1)\bmod 2$.
Reflection preserves this distance, which changes by one across
every edge except $\{1-(p-1)/2,1+(p-1)/2\}$. Hence
\begin{subequations}
\begin{align}
  \eta(2-w)&=\eta(w),\label{affine:eq:reflection}\\
  \{\eta(w),\eta(w-1),\eta(w-2)\}&=\{0,1\}.\label{affine:eq:triples}
\end{align}
\end{subequations}

Let $i_c\in\{0,1,2\}$ represent the column exponent $k+e$ modulo $3$.
We reverse the order of the representatives for $e=1$ by setting
\[
  d=\begin{cases}
     i_c,&e=0,\\
     2-i_c,&e=1,
  \end{cases}
  \qquad d\equiv e+(-1)^e k\pmod3,\qquad h=w+d\in\F_p.
\]
Here $e,i_c,d$ are read modulo $3$ in exponents and modulo $p$ in
vector coordinates. Suppressing the subscript $j$, put
\begin{equation}\label{affine:eq:choice}
  x=(S_V^e(h-u,h),-e),\qquad
  c=(S_V^e(w-d+u,u),k+e),\qquad
  s=((s_0,s_0),0),
\end{equation}
where $s_0\in\F_p^\times$ will be chosen so that $B$ determines $w$.
We can read off $w$ from the first coordinate of the vector part
of $xc$ without knowing $e$. Indeed, when $e=1$, applying $S_V$ to
both vectors compensates in this coordinate for the factor $R_V^{-1}$
in~\eqref{affine:eq:law}.

For a row $x=(v,-e)$ write $(a,h)=S_V^ev$. By~\eqref{affine:eq:choice},
$u=h-a$ and $w=h-d$. Thus the indices in this row are precisely
\[
  j=\bigl((-1)^e(d-e),h-a,h-d\bigr),\qquad
  d\in\{0,1,2\},\quad \eta(h-d)=e.
\]
By~\eqref{affine:eq:triples}, one or two values of $d$ are admissible.
Rows in $Vr$ are unused.

For a column $c=(v,i_c)$, we have $v_1-v_2=(-1)^e(w-d)$, so
\[
  t=v_1-v_2+i_c=
  \begin{cases}
    w,&e=0,\\
    2-w,&e=1
  \end{cases}
  \qquad\text{in }\F_p.
\]
By~\eqref{affine:eq:reflection}, $e=\eta(t)$. Thus $c$ determines
$k=i_c-e$, $u=(S_V^ev)_2$ and $w=2e+(-1)^et$.

The symbol $xc$ has exponent $k$. Since $R_V^{-1}S_V(a,b)=(a-b,-b)$,
its vector coordinate is
\[
  S_V^e(h-u,h)+R_V^{-e}S_V^e(w-d+u,u)=\bigl(2w,h+(1-3e)u\bigr).
\]
For the shifts in~\eqref{affine:eq:F}, put $T_e=R_V^eS_V^e$.
By~\eqref{affine:eq:law}, $x^{-1}=(-T_e(h-u,h),e)$.
Since $k+2e=k-e$ in $\F_3$, we get $A=(v_A,k-e)$ and $B=(v_B,-k)$ with
\[
  \begin{aligned}
    v_A&=T_e\bigl((w-d+u,u)-(h-u,h)\bigr)=T_e(2u-2d,u-h),\\
    v_B&=T_e\bigl((s_0,s_0)+S_V(w-d+u,u)-(h-u,h)\bigr)\\
       &=T_e(2u-h+s_0,u-2d+s_0).
  \end{aligned}
\]
To eliminate $u$, define $\lambda\colon V\to\F_p$ by
$\lambda(v)=v_1-2v_2$. Since $T_0=I$ and $T_1(a,b)=(-a,b-a)$,
we have $\lambda T_e=\lambda$, so
\[
  \lambda(v_A)=2w,\qquad \lambda(v_B)=3d-w-s_0.
\]
Taking $s_0=3d-2$ gives $\lambda(v_B)=2-w$. The three possible values
$-2,1,4$ of $s_0$ are nonzero for $p\ge5$, so $s$ generates $H^\theta$.
Since $T_e^{-1}=T_e$, we have $(T_e^{-1}v)_2=v_2-ev_1$.
This gives the last column of \cref{affine:tab:coordinates}.

\begin{table}[htbp]
  \centering
  \small
  \caption{Coordinates of the marked symbol $xc$ and the shifts $A,B$.}\label{affine:tab:coordinates}
  \begin{tabular}{*{4}{>{$}r<{$}}}
    \toprule
    (v,i)&i&\text{coordinate determining }w&\text{coordinate determining }u\\
    \midrule
    xc&k&v_1=2w&v_2=h+(1-3e)u\\
    A&k-e&\lambda(v)=2w&v_2-ev_1=u-h\\
    B&-k&\lambda(v)=2-w&v_2-ev_1=u+d-2\\
    \bottomrule
  \end{tabular}
\end{table}

For each of $xc,A,B$, the third column of \cref{affine:tab:coordinates}
gives $w$ and hence $e$. The exponent then determines $k$, so
$i_c,d,h$ are known. The last column determines $u$ since its coefficient
is $1$ or $-2$. Thus $c,xc,A,B$ each run through $H$ once.

By~\eqref{lift:eq:translations} we obtain $\mathcal P(B_p,z)$ with
distinct marked columns. Since $|H|=3p^2$ and $|H^\theta|=p$, each part
induces one $M_{2p}$ and $(3p^2-p)/(2p)=(3p-1)/2$ prisms
$\mathcal C_{4p}\cartprod K_2$.
\end{proof}

We can now deal with an arbitrary nontrivial elementary abelian
$p$-group as kernel.

\begin{lemma}\label{affred:lem:over-s3}
Let $G=H\rtimes\langle z\rangle$, where $|H|$ is odd and $|z|=2$.
Suppose that $K\le H$, $K\trianglelefteq G$, $K\cong C_p^n$ for some
$n\ge1$ and some prime $p\ge5$, and $G/K\cong S_3$. Then
$\mathcal P(G,z)$ holds with distinct marked columns.
\end{lemma}

\begin{proof}
Fix $\pi\colon G\twoheadrightarrow S_3$ with kernel $K$. Since
$[G:H]=2$ and $K\le H$, we have $\pi(H)=A_3$ and $\pi(z)$ is a
transposition. Regard $K$ as an $\F_pS_3$-module under conjugation.

Suppose first that $K$ is irreducible. We seek a complement containing $z$.
Since $|H|=3|K|$ and $p\ge5$, the Sylow $3$-subgroups of $H$ have order
three and $|\operatorname{Syl}_3(H)|$ divides $|K|$. The orbits of
$\langle z\rangle$ on $\operatorname{Syl}_3(H)$ have size $1$ or $2$.
Since $|K|$ is odd, $z$ normalises some $J_3\in\operatorname{Syl}_3(H)$. Then
$J_6=J_3\rtimes\langle z\rangle$ has order six and meets $K$ trivially.
Thus $\pi|_{J_6}$ identifies $J_6$ with $S_3$ and $G=K\rtimes J_6$.

By \cref{affred:lem:modules}, the action is trivial, sign or standard.
The trivial action gives $C_p\times S_3$. For the sign action, $J_3$
centralises $K$ and $z$ inverts both factors of $K\times J_3\cong C_{3p}$,
giving $D_{3p}$ with complement $\langle z\rangle$. Both cases follow
from \cref{invbridge:lem:cpxs3}. The standard action gives $B_p$ with
$z$ a transposition in the complement, so \cref{affine:thm:uniform} applies.

Now suppose $K$ is reducible. Choose a maximal proper submodule $U$.
Then $U\ne0$, $U\trianglelefteq G$ and $K/U$ is irreducible. Since $U\le H$,
$\operatorname{ord}(zU)=2$ and $G/U=(H/U)\rtimes\langle zU\rangle$.
The epimorphism $\bar\pi\colon G/U\twoheadrightarrow S_3$ given by
$\bar\pi(gU)=\pi(g)$ has kernel $K/U$, so $(G/U)/(K/U)\cong S_3$.
The irreducible case now gives $\mathcal P(G/U,zU)$ with distinct
marked columns. Since $U$ is abelian of order prime to six,
\cref{e3:cor:prime-to-three} provides lifting data on $U$ for
conjugation by $z$. In particular, $E_U$ is a transversal.
By \cref{oddker:lem:lift}\textup{(a)}, the partition of $L_{G/U}$
lifts to one witnessing $\mathcal P(G,z)$, and
\[
  m_C(E_G)\le m_C(E_{G/U})m_C(E_U)=1.\qedhere
\]
\end{proof}

\section{Proof of the main theorem}\label{gns:sec}

It remains to prove \cref{full:thm:allodd} and to deduce
\cref{main:classification}. Let $G=H\rtimes P$ be as in
\cref{prelim:lem:reduction} and let $z$ be the unique involution in
$P$. We fix $|P|$ and induct on $|H|$.
The cases $H=1$ and $H$ a nontrivial cyclic $3$-group were dealt
with in \cref{liftall:lem:base,cy:thm:base}, respectively.
Our task is now to find a nontrivial subgroup $K\le H$, normal
in $G$ and admitting the lifting data of \cref{local:sec}, by
considering the Fitting subgroup of $H$.
If $G/K\not\cong S_3$, then by the induction hypothesis we have
$\mathcal P(G/K,zK)$. By \cref{oddker:lem:lift}\textup{(a)}
we obtain $\mathcal P(G,z)$. For the case $G/K\cong S_3$ we use
the constructions of \cref{local:sec,affine:sec:uniform}.

\begin{lemma}\label{gns:lem:fitting-reduction}
Let $1\ne H$ be of odd order. Then at least one of the following holds.
\begin{enumerate}[label=\textup{(\roman*)}]
\item $H$ is a cyclic $3$-group.
\item $H$ has a nontrivial characteristic elementary abelian $p$-subgroup for some prime $p\ge5$.
\item $H$ has a characteristic subgroup of order at least nine, class at most two and exponent three.
\end{enumerate}
\end{lemma}

\begin{proof}
Write $O_p(H)$ for the largest normal $p$-subgroup of $H$. By the
Feit--Thompson theorem~\cite{OddOrder}, $H$ is soluble. Since $H\ne1$,
its Fitting subgroup satisfies~\cite{Aschbacher}
\[
  1\ne F(H)=\prod_{p\mid |H|} O_p(H),\qquad C_H(F(H))\le F(H).
\]
If $O_p(H)\ne1$ for some $p\ge5$, then $\Omega_1(Z(O_p(H)))$ is
nontrivial, elementary abelian and characteristic in $H$. This gives (ii).

Otherwise $T=F(H)=O_3(H)\ne1$. If $T$ is noncyclic,
$\Omega_1(Z_2(T))$ is characteristic in $T$ and hence in $H$.
Applying \cref{gns:cor:involution} with $p=3$ and $\theta=\id_T$ gives (iii).

Finally, if $T\cong C_{3^\nu}$, $\nu\ge1$, then $T\le C_H(T)\le T$.
Conjugation embeds $H/T$ in $\operatorname{Aut}(T)$. Thus
\[
  [H:T]\mid |\operatorname{Aut}(T)|=2\cdot3^{\nu-1}.
\]
Since $[H:T]$ is odd, $H$ is a $3$-group. Hence $H=O_3(H)=T$, giving (i).
\end{proof}

\begin{proof}[Proof of \cref{full:thm:allodd}]
Let $G=H\rtimes\langle a\rangle$, $m=|a|=2^d\ge2$ and $z=a^{m/2}$.
Suppose $G\not\cong S_3$. Fix $m$ and induct on $|H|$. For $H=1$
apply \cref{liftall:lem:base} to $C_m$. For $H$ a nontrivial cyclic
$3$-group apply \cref{cy:thm:base}.

In the remaining cases we lift from $G/K$ unless $G/K\cong S_3$.
To control this exception, choose $K\le H$ of least order subject to
$K\trianglelefteq G$ and
\[
   K\cong C_p^s\quad(p\ge5\text{ prime},\ s\ge1),
   \qquad\text{or}\qquad
   \exp K=3,\quad |K|\ge9.
\]
Such a subgroup exists by \cref{gns:lem:fitting-reduction}, since
every characteristic subgroup of $H$ is normal in $G$.
Let $\alpha$ be conjugation by $z$ on $H$ and $\theta=\alpha|_K$.
Since $\theta^2=\id_K$, we obtain lifting data for $(K,\theta)$
from \cref{e3:cor:prime-to-three} in the first case and
\cref{e3:thm:exponentthree} in the second.

Since $K\cap\langle a\rangle=1$,
\[
   G/K=(H/K)\rtimes\langle aK\rangle,\qquad
   \operatorname{ord}(aK)=m,\qquad (aK)^{m/2}=zK.
\]
If $G/K\not\cong S_3$, induction gives $\mathcal P(G/K,zK)$
as $|H/K|<|H|$. Now \cref{oddker:lem:lift}\textup{(a)} gives
$\mathcal P(G,z)$.

It remains to treat $G/K\cong S_3$. From $m[H:K]=6$ and $[H:K]$ odd
we get $m=2$, $a=z$ and $[H:K]=3$. For $K\cong C_p^s$, $p\ge5$,
the result follows from \cref{affred:lem:over-s3}.

Suppose then that $\exp K=3$ and $|K|\ge9$. We show that $|K|=9$.
By Cauchy's theorem $K$ is a $3$-group, and so is $H$ since $[H:K]=3$.
Apply \cref{gns:cor:involution} with $T=H$, $E=K$ and $\alpha$
to obtain
\[
   D\le K,\qquad D\cong C_3^2,\qquad D\trianglelefteq H,\qquad zDz^{-1}=D.
\]
Since $G=\langle H,z\rangle$, we have $D\trianglelefteq G$. Now
$\exp D=3$ and $|D|=9$, so minimality gives $|K|\le|D|$. Thus $K=D$.

Now $|H|=[H:K]|K|=27$ and $x^3\in K$ for every $x\in H$, so $x^9=1$.
Since $\alpha^2=\id_H$, \cref{e3:thm:exponentthree} applies if
$\exp H=3$ and \cref{e3:lem:order27} applies if $\exp H=9$.
Both give $\mathcal P(H\rtimes_\alpha\langle z\rangle,z)$,
completing the induction.
\end{proof}

\begin{proof}[Proof of \cref{main:classification}]
Let $P\in\operatorname{Syl}_2(G)$. If $P=1$ or $P$ is noncyclic,
the Hall--Paige theorem gives a transversal, so $\chi(L_G)=N$
by \cref{main:sec}.

Otherwise $L_G$ has no transversal and $\chi(L_G)\ge N+2$.
For $G\cong S_3$ the required partition is given by \cref{prelim:lem:six}.
For $G\not\cong S_3$, write $G=H\rtimes P$ by
\cref{prelim:lem:reduction} and let $z$ be the unique involution in $P$.
By \cref{full:thm:allodd} we have $\mathcal P(G,z)$, so
\cref{prelim:lem:colouring} applies. In either case we obtain a partition
into partial transversals with
\[
  L_G=\bigsqcup_{i=1}^{N+2}T_i,\qquad
  |T_1|=\cdots=|T_N|=N-1,\qquad |T_{N+1}|=|T_{N+2}|=N/2.
\]
This attains the lower bound with the asserted class sizes.
\end{proof}

\begin{remark}\label{main:rem:diagonal}
We conclude with an application of \cref{main:classification} to
the diagonal graphs of Bailey and Cameron~\cite{BaileyCameron}.
For $m\ge2$ the graph $\Gamma_D(G,m)$ has vertex set $G^m$.
Distinct vertices $(x_i),(y_i)\in G^m$ are adjacent if they differ
in exactly one coordinate or if $y_i=gx_i$ for all $i$ and some
$g\in G$. For $m=2$ the map $(x,y)\mapsto(x^{-1},y)$ is an
isomorphism from $\Gamma_D(G,2)$ to $\Gamma(L_G)$. The cells
corresponding to $(x,y)$ and $(x',y')$ contain the same symbol
if and only if $x^{-1}y=(x')^{-1}y'$, or equivalently,
$(x',y')=(gx,gy)$ for some $g\in G$.
Thus \cref{main:classification} proves the conjecture of Bagi\'nski,
Grzeszczuk and Zabielski~\cite{BGZ}.
For even $m>2$, it follows from the homomorphisms of Bailey and
Cameron~\cite{BaileyCameron} that
\[
  \chi(\Gamma_D(G,m))\le\chi(\Gamma_D(G,2))=\chi(L_G)\le N+2.
\]
Bailey and Cameron conjectured that $\chi(\Gamma_D(G,m))=N+2$
for every even $m>2$ when $P$ is nontrivial and cyclic.
\end{remark}

\section*{Acknowledgements}
The author is deeply grateful to his supervisor, Professor Tao Feng, for his constant encouragement and many helpful discussions throughout this work. This research was supported by the National Key R\&D Program of China under Grant No.~2025YFA1017700.

\section*{AI Declaration}
The author used ChatGPT 6.0 Astra to help develop the proofs,
particularly the arguments involving Lie rings in \cref{local:sec}.
The author takes full responsibility for the entire content
of this paper.

\end{document}